\documentclass[11pt,reqno]{amsart}
\usepackage[T1]{fontenc}
\usepackage{amsmath,amssymb,amsthm}
\usepackage[top=2.7cm,bottom=2.7cm,left=2.7cm,right=2.7cm]{geometry}
\usepackage[colorlinks=true,linkcolor=blue,citecolor=blue,urlcolor=blue]{hyperref}
\usepackage{microtype}
\usepackage{needspace}

\newcommand{\C}{\mathbb C}
\newcommand{\R}{\mathbb R}
\newcommand{\Z}{\mathbb Z}
\newcommand{\Q}{\mathbb Q}
\newcommand{\cH}{\mathcal H}
\newcommand{\Wsig}{\mathbb W}
\newcommand{\eps}{\varepsilon}
\DeclareMathOperator{\Hom}{Hom}
\DeclareMathOperator{\End}{End}
\DeclareMathOperator{\Ext}{Ext}
\DeclareMathOperator{\Irr}{Irr}
\DeclareMathOperator{\Tr}{Tr}
\DeclareMathOperator{\HS}{HS}
\DeclareMathOperator{\sig}{sig}
\DeclareMathOperator{\cInd}{c-Ind}

\newtheorem{theorem}{Theorem}[section]
\newtheorem{proposition}[theorem]{Proposition}
\newtheorem{lemma}[theorem]{Lemma}
\newtheorem{corollary}[theorem]{Corollary}
\theoremstyle{definition}
\newtheorem{definition}[theorem]{Definition}
\newtheorem{remark}[theorem]{Remark}

\numberwithin{equation}{section}

\title[Transfer of unitarity]
{Transfer of unitarity to Hecke algebras of Bernstein components}
\author{Dan Ciubotaru}
\date{}
\expandafter\providecommand\csname subjclassname@2020\endcsname
  {\textup{2020} Mathematics Subject Classification}

\begin{document}
\begin{abstract}
Suppose the Hecke algebra for a
Bushnell--Kutzko type of a Bernstein component is $*$-isomorphic to (a matrix algebra over) an affine Hecke algebra with positive parameters, extended by a finitely generated virtually abelian group acting by automorphisms of the affine Dynkin diagram and twisted by a unitary scalar cocycle. We prove that the isomorphism preserves unitarity. This setting applies to
the types having the presentations of Adler, Fintzen, Mishra, and Ohara,
in particular to all Kim--Yu types under the hypotheses of the AFMO
reduction theorem. As a corollary, we obtain that Aubert--Zelevinsky duality preserves
unitarity in every such Bernstein component. In particular, this is the case for any Bernstein component of a
$p$-adic group that splits over a tamely ramified extension, when $p$ does not divide the order of
the absolute Weyl group.
\end{abstract}
\maketitle

\section{Introduction}\label{sec:introduction}

\subsection{}
Let $F$ be a nonarchimedean local field with finite residue field, and let
$G=\mathbf G(F)$, where $\mathbf G$ is a connected reductive group defined
over $F$. We consider complex smooth $G$-representations. Let
$\cH=\cH(G)$ be the convolution algebra of locally constant, compactly
supported functions on $G$ with respect to a fixed Haar measure. The
natural conjugate-linear anti-involution (star operation) is
\[
 f^*(g)=\overline{f(g^{-1})}.
\]
If $(\mathcal K,\rho)$ is a Bushnell--Kutzko type, the functor
\begin{equation}\label{intro:equivalence}
 V\longmapsto V_\rho=\Hom_{\mathcal K}(\rho,V)
\end{equation}
is an equivalence from the direct sum of the finitely many Bernstein
components for the type onto the category of unital left modules
for the Hecke algebra $\cH_\rho$. The algebra $\cH_\rho$
inherits a natural conjugate-linear involution and a canonical positive
trace. By the Plancherel theory of types~\cite{BHK}, the
equivalence~\eqref{intro:equivalence} identifies the irreducible tempered
representations on the two sides. The corresponding question for unitarity
is harder: an invariant Hermitian form on $V_\rho$
lifts formally to $V$, but there is no simple reason for the lift of a
positive definite form to remain positive definite.

Barbasch and Moy treated the Iwahori case for split
groups~\cite{BM89,BM93}, using Vogan's signature character and the
structure of the Iwahori--Hecke algebra. When the Hecke algebra of a type is an 
extended affine Hecke algebras with geometric parameters, Barbasch and the
author proved the transfer of unitarity under certain compatibility hypotheses for the parabolic Hecke subalgebras
\cite[Theorem~1.2.1, arXiv version]{BC13}. In~\cite{Ciu18}, a different approach was proposed, namely a unitarity
criterion in terms of a rigidity condition on the compact cocenter
of the type algebra. The relation between rigid cocenters and unitarity
for affine Hecke algebras was also considered in~\cite[\S9]{CH17}. Unfortunately,
the argument for the depth-zero claim in~\cite[Proposition~5.4]{Ciu18} is
incomplete: it does not establish the required rigidity condition on
the relevant compact cocenter.

This is the starting point for the paper. We replace the rigidity condition
of~\cite{Ciu18} by a criterion on projective rank functions, and to verify
this criterion for the Hecke algebras described by Adler, Fintzen, Mishra,
and Ohara~\cite{AFMO1,AFMO2}. In the process, we give an interpretation of the signature
character as a linear functional on the compact cocenter.

The structure theorem for depth-zero types is originally due to
Morris~\cite[Theorem~7.12]{Mor93}. We work with the AFMO formulation
because it also covers the depth-zero types arising in the Kim--Yu
reduction and explicitly preserves the $*$-involution used to compute
signatures.

We mention that, recently, Caprace, Lou\'e, and Thom \cite[Theorem~A and Corollary~B]{CLT26}  proved the unitarity transfer for $V\mapsto V^B$, $B$ a chamber stabilizer, by different, geometric methods. 
\subsection{}
We now describe the algebras that occur in the main theorem. Let
$(W_{\mathrm{aff}},S_{\mathrm{aff}})$ be a finite product of irreducible
affine Weyl Coxeter systems; by convention, this includes the empty
product ($W_{\mathrm{aff}}=\{1\}$, $S_{\mathrm{aff}}=\emptyset$,
$R=\C$), which arises for tori and twisted group algebras. Let
$q:S_{\mathrm{aff}}\to\R_{>0}$ be a parameter function constant on
$W_{\mathrm{aff}}$-conjugacy classes of simple reflections, and put
$R=\cH(W_{\mathrm{aff}},q)$. Thus $R$ is the complex associative algebra
with basis $\{T_w : w\in W_{\mathrm{aff}}\}$ subject to the relations
\[
 (T_s+1)(T_s-q_s)=0,\qquad
 T_wT_{w'}=T_{ww'}\quad\text{if }\ell(ww')=\ell(w)+\ell(w').
\]
We equip $R$ with the conjugate-linear anti-involution determined by
$T_w^*=T_{w^{-1}}$ and the trace functional $\tau_R(T_w)=\delta_{w,1}$.

Let $\Omega$ be a finitely generated virtually abelian group acting on
$(W_{\mathrm{aff}},S_{\mathrm{aff}})$ by Coxeter diagram automorphisms
and preserving $q$. For a normalized scalar $2$-cocycle
$\mu:\Omega\times\Omega\to S^1$, where $S^1=\{z\in\C:|z|=1\}$ and
$\mu(1,\omega)=\mu(\omega,1)=1$, define the twisted crossed product
\begin{equation}\label{intro:crossed-product}
 A=R\rtimes_\mu\Omega
   =\bigoplus_{\omega\in\Omega}R u_\omega,
 \qquad
 u_\omega r u_\omega^{-1}=\omega(r),\quad
 u_\omega u_\eta=\mu(\omega,\eta)u_{\omega\eta}.
\end{equation}
The involution extends conjugate-linearly to $A$ by
$u_\omega^*=u_\omega^{-1}$ (which is compatible with the cocycle relation
because $|\mu(\omega,\eta)|=1$), and the \emph{canonical trace} on $A$ is
\[
 \tau_A\!\left(\sum_{\omega\in\Omega} r_\omega u_\omega\right)=\tau_R(r_1).
\]
We call $A$, equipped with this involution and trace, an
\emph{affine crossed product}.

Let $M_n(\mathcal R)$ denote the $n\times n$ matrix algebra with entries
in a ring $\mathcal R$, endowed with the conjugate-transpose involution
and the trace $\Tr\otimes\tau$ whenever $\mathcal R$ carries an involution
and a trace $\tau$. A $*$-isomorphism between $*$-algebras with positive
traces is called \emph{trace-compatible} if it carries one trace to a
positive scalar multiple of the other.

\begin{theorem}\label{intro:main}
Let $(\mathcal K,\rho)$ be a Bushnell--Kutzko type. Suppose that  $M_a(\cH_\rho)\simeq M_b(A)$ is a $*$-isomorphism of algebras, where $A$ is an 
affine crossed product $A$ and $a,b$ are positive integers. Then the functor \eqref{intro:equivalence} preserves unitarity, i.e.,
 induces a bijection between the irreducible
unitary representations.
\end{theorem}

Because our proof relies on rank identities holding on all
finite-dimensional modules, a $*$-isomorphism of algebras suffices for
Theorem~\ref{intro:main}. When the presentation is also trace-compatible,
it extends to an isomorphism between the matrix algebras over the reduced
completions, and therefore identifies the corresponding irreducible
tempered modules as well. The AFMO presentations have this additional
property, see Proposition~\ref{app:afmo-normalization}.  Combining
Theorem~\ref{intro:main} with the reduction to depth zero
of~\cite{AFMO2} yields the following corollary, see Section~\ref{sec:applications}.

\begin{corollary}\label{intro:kimyu}
Suppose that $\mathbf G$ splits over a tamely ramified extension of $F$
and that the residue characteristic is different from $2$. Then the
equivalence~\eqref{intro:equivalence} attached to every Kim--Yu type
preserves unitarity.
\end{corollary}

\subsection{}
We outline the main steps of the proof. If $P$ is a finitely generated
projective left module over a unital algebra $A$, its \emph{rank function}
on finite-dimensional left $A$-modules $T$ is
\begin{equation}\label{intro:rank-pairing}
 T\longmapsto\langle P,T\rangle=\dim\Hom_A(P,T).
\end{equation}
For every affine crossed product $A$, we express this function,
simultaneously for all finite-dimensional $T$, as a finite complex linear
combination of the trace functions
\[
 T\longmapsto\Tr_T(p),
\]
where $p$ ranges over minimal self-adjoint projections in parahoric
subalgebras of $A$. In fact, it suffices to use twisted crossed products
of finite parabolic Hecke subalgebras by finite cyclic groups stabilizing
their simple systems. This identity already holds in the cocenter of $A$
for the Hattori--Stallings class of $P$ (Theorem~\ref{alg:rank-theorem}).
For the transfer of unitarity, it suffices that on irreducible tempered
modules each rank function be a linear combination of traces of
self-adjoint matrix projections over $A$; we call this the
\emph{rank-generation condition} on those modules. Note that generation
of $K_0(G)$ by compact induction~\cite{Dat00,BL23} does not by itself
produce self-adjoint projections over the type algebra, as explained in
Remark~\ref{pre:global-generation}.

We determine the projective trace image in the ordinary cocenter
$\overline A$ in two stages (Sections~\ref{sec:algebra}
and~\ref{sec:finite-factor}). Firstly, restriction to finite-index subgroups
and a grading argument on a crossed product by a permutation lattice
reduce the calculation to finite cyclic subgroups
(Proposition~\ref{alg:cyclic-reduction}). Secondly, for a finite cyclic
group of based automorphisms we combine the cocenter basis with
Solleveld's scaling theorem~\cite{CH17,Sol12}. A general automorphism of
the affine diagram can move a special vertex; this issue is addressed in Section~\ref{sec:finite-factor}). The resulting
projective trace image has a bases indexed by the finite-order conjugacy
classes that survive the scalar cocycle, and each such basis element has a
representative in a parahoric subalgebra.

\subsection{}
On the representation-theoretic side (Sections~\ref{sec:signatures}
and~\ref{crit:section}), we formulate characters and signatures as linear
functionals on the compact cocenter $\overline{\cH}_c(G)$. The ordinary
compact character of an admissible representation $V$ is
$\Theta_V^c(c)=\Tr_V(c)$. For a finite-length admissible representation
$V$ equipped with a nondegenerate invariant Hermitian form $h$, we
construct a canonical linear functional
\[
 \operatorname{Sig}_{V,h}:\overline{\cH}_c(G)\longrightarrow\C[s]/(s^2-1)
\]
admitting a finite tempered expansion
$\operatorname{Sig}_{V,h}=\sum_i(a_i+b_i s)\Theta_{T_i}^c$
(see Theorem~\ref{sig:theorem} and, for the finite-length case, the
discussion following Corollary~\ref{sig:global-properties}). Evaluating
$\Theta_V^c$ and $\operatorname{Sig}_{V,h}$ on the Hattori--Stallings
classes $\HS_G(\cInd_K^G\tau)$ recovers, respectively, the multiplicity
and the signature of the $\tau$-multiplicity space. Evaluating
$\operatorname{Sig}_{V,h}$ on classes of self-adjoint matrix projections
likewise computes signatures for finite-dimensional $*$-subalgebras of
type corners. The tempered expansion is established by deforming $V$ to
the tempered endpoint, where the specialized intertwining form may be
degenerate: its Jantzen filtration supplies the initial signature
(Proposition~\ref{sig:deformation}), and a classical argument with the squared
norm of the Langlands exponent shows that the induction terminates
(Lemma~\ref{sig:height-drop}).

Now let $V$ be an irreducible representation in the Bernstein component for $(\mathcal K,\rho)$, and suppose that $V_\rho$ is unitary.
Let $h$ be the unique invariant Hermitian form on $V$ inducing a chosen
positive definite invariant form on $V_\rho$
(Lemma~\ref{crit:hermitian-morita}). The coefficient of $s$ in
$\operatorname{Sig}_{V,h}$ is a finite linear combination of tempered
compact characters and vanishes on the classes of all self-adjoint matrix
projections over the type algebra. Applying the rank identities of
Theorem~\ref{alg:rank-theorem} to this linear combination shows that it vanishes on every Hattori--Stallings
class in the Bernstein component. In particular, the negative index of $h$
on $V^J$ is zero for every compact open subgroup $J$. Since $V$ is smooth, it follows that the form $h$ is positive definite.

\subsection{}
Theorem~\ref{intro:main} has an important consequence for Aubert--Zelevinsky duality.
For an irreducible smooth representation $\pi$ of $G$, let
$\operatorname{AZ}_G(\pi)$ denote its normalized irreducible Aubert--Zelevinsky dual.

\Needspace{7\baselineskip}
\begin{corollary}\label{intro:aubert}
Under the hypotheses of Theorem~\ref{intro:main}, let $\pi$ be an
irreducible representation in the Bernstein summand defined by
$(\mathcal K,\rho)$. Then $\operatorname{AZ}_G(\pi)$ is unitary if and
only if $\pi$ is unitary. In particular, this holds in every component
covered by a Kim--Yu type under the hypotheses of
Corollary~\ref{intro:kimyu}. If $\mathbf G$ splits over a tamely ramified
extension and $p$ does not divide the order of the
absolute Weyl group, then Aubert duality preserves unitarity in every
Bernstein component of $G$.
\end{corollary}

For $\mathrm{GL}_n(F)$, preservation of unitarity follows from Tadi\'c's
description of the unitary dual and of Zelevinsky duality on its
parameters~\cite[Theorems~A and~B]{Tad86}. Barbasch and Moy used a Hecke
algebra involution to prove preservation of unitarity at real
infinitesimal character in the Iwahori-spherical block of a split group
with connected center~\cite[Theorem~1.2]{BM89}.  Using
Nori--Prasad's $\Ext$ characterization~\cite{NP20}, we show in
Section~\ref{sec:aubert} that the irreducible AZ dual corresponds to
twisting the $A$-module by an explicit involutive automorphism $\iota$ of
$A$: its restriction to $R$ is the Iwahori--Matsumoto involution, it
multiplies each extension generator $u_\omega$ by the product of two
orientation characters, and it commutes with the $*$-operation.

\section{Types, projective ranks, and compact characters}\label{sec:preliminaries}

In this section we collect the basic facts concerning Bushnell--Kutzko
types, reduced completions, projective rank generation, the compact
cocenter, and Hermitian signatures that will be used throughout the paper.

\subsection{}
Let $\mathfrak B(G)$ be the set of Bernstein components of $G$. For a
finite subset $\mathfrak S\subset\mathfrak B(G)$, let
$\mathcal C^{\mathfrak S}(G)$ denote the corresponding direct summand of
the category of smooth $G$-representations, and let $z_{\mathfrak S}$ be
its central idempotent projector. We use the term \emph{type} for a
Bushnell--Kutzko type $(\mathcal K,\rho)$ associated to such a finite
summand. Here $\rho$ is an irreducible smooth representation of a compact
open subgroup $\mathcal K$ on a finite-dimensional space $E_\rho$, and
the self-adjoint idempotent
\begin{equation}\label{pre:type-idempotent}
 e_\rho(g)=\frac{\dim E_\rho}{\operatorname{vol}(\mathcal K)}
       \Tr\rho(g^{-1})\,1_{\mathcal K}(g)
\end{equation}
is \emph{special}: writing $e=e_\rho$ and $A_e=e\cH e$, the functors
\begin{equation}\label{pre:morita}
 V\longmapsto eV,\qquad
 U\longmapsto\cH e\otimes_{A_e}U
\end{equation}
are mutually inverse equivalences between $\mathcal C^{\mathfrak S}(G)$
and the category of unital left $A_e$-modules. We use these equivalences
on all smooth modules in $\mathcal C^{\mathfrak S}(G)$, not only on those
of finite length; see~\cite[\S3]{BK}.

Fix a positive definite invariant Hermitian form on $E_\rho$, and set
$\cH_\rho=\End_G(\cInd_{\mathcal K}^G\rho)^{\mathrm{op}}$, where $\cInd$
denotes compact induction, so that $V_\rho=\Hom_{\mathcal K}(\rho,V)$ is
naturally a left $\cH_\rho$-module. In the convolution model
of~\cite[\S4.1]{BHK}, elements of $\cH_\rho$ are compactly supported
functions $f:G\to\End_\C(E_\rho^\vee)$ satisfying
$f(k_1gk_2)=\rho^\vee(k_1)f(g)\rho^\vee(k_2)$ for $k_1,k_2\in\mathcal K$.
With $\dagger$ denoting the adjoint for the form induced on $E_\rho^\vee$,
the involution on $\cH_\rho$ is
\[
 f^*(g)=f(g^{-1})^\dagger.
\]
The matrix decomposition of~\cite[\S4.4]{BHK} gives a $*$-isomorphism
and a compatible identification of modules,
\begin{equation}\label{pre:matrix-corner}
 A_e\simeq\End_\C(E_\rho)\otimes\cH_\rho,
 \qquad eV\simeq E_\rho\otimes V_\rho.
\end{equation}
A Hermitian form on $V_\rho$ is positive definite if and only if its
tensor product with the chosen form on $E_\rho$ is positive definite on
$eV$.

Normalize the Haar measure so that $\operatorname{vol}(\mathcal K)=1$,
and put $d_\rho=\dim E_\rho$. By Schur's lemma, $f(1)$ is a scalar
endomorphism for every $f\in\cH_\rho$, and its scalar value
\begin{equation}\label{pre:type-trace}
 \tau_\rho(f)=d_\rho^{-1}\Tr(f(1))
\end{equation}
is the \emph{canonical trace} of $\cH_\rho$. Under
\eqref{pre:matrix-corner}, the restricted Plancherel trace
$h\mapsto h(1)$ on $A_e$ corresponds to
$d_\rho(\Tr_{E_\rho}\otimes\tau_\rho)$, where $\Tr_{E_\rho}$ is the
ordinary matrix trace. Indeed, by~\cite[(4.4.1)]{BHK}, the function
corresponding to $a\otimes f$ evaluates at the identity to
$d_\rho\Tr(f(1)\,{}^ta)=d_\rho\tau_\rho(f)\Tr(a)$. In particular, the
$*$-isomorphism in~\eqref{pre:matrix-corner} is trace-compatible.

\subsection{}
We next recall a few facts about completions. A \emph{positive trace} on
a unital $*$-algebra $A$ is a linear trace $\tau:A\to\C$ satisfying
$\tau(a^*a)>0$ for all $a\ne0$. All $*$-algebras with positive trace
considered in this paper have bounded left multiplication on their
Hilbert-space completion with respect to $\langle a,b\rangle=\tau(b^*a)$.
The \emph{reduced completion} $C_r^*(A)$ is the operator-norm closure of
$A$ in this left regular representation. On $M_n(A)$ we always use the
positive trace $\Tr\otimes\tau$. Every trace-compatible $*$-isomorphism
extends uniquely to an isomorphism of reduced completions.

An irreducible finite-dimensional $A$-module is called \emph{tempered} if,
for some positive definite Hermitian form on it, the action of $A$ extends
to a $*$-representation of $C_r^*(A)$. (For affine Hecke algebras, the
usual definition of temperedness for general finite-length modules uses
the Schwartz completion and allows nonsplit extensions~\cite[\S1.3]{OS09}.
For instance, for $A=\C[z^{\pm1}]$ with $z^*=z^{-1}$, the module
$A/(z-1)^2$ is tempered in the Schwartz sense since its only weight is
$1$, whereas $z$ acts with a nontrivial Jordan block and therefore cannot
be unitary for any positive definite form.)

For any self-adjoint idempotent $e\in\cH(G)$, the reduced completion of
$e\cH e$ with respect to the restricted Plancherel trace is
\begin{equation}\label{pre:reduced-corner}
 C_r^*(e\cH e)=eC_r^*(G)e;
\end{equation}
see~\cite[\S3.5, (3.5.3)]{BHK}. In particular, if $T$ is an irreducible
tempered $G$-representation with $eT\ne0$, then $eT$ is a
finite-dimensional $*$-representation of $C_r^*(e\cH e)$. For a type,
this gives one direction of the tempered correspondence
in~\cite[Theorem~A]{BHK}.

\begin{lemma}\label{pre:finite-positive}
Let $A$ be a unital $*$-algebra equipped with a positive trace $\tau$.
Every finite-dimensional $*$-subalgebra $D\subset M_n(A)$ is a
finite-dimensional $C^*$-algebra. In particular, $D$ is semisimple and
its cocenter is spanned by the classes of self-adjoint projections.
\end{lemma}
\begin{proof}
Restrict $\Tr\otimes\tau$ to $D$ to obtain a positive definite inner
product on $D$. Left multiplication defines a $*$-representation of $D$
on this finite-dimensional Hilbert space. This representation is faithful
even if $D$ does not contain the identity of $M_n(A)$: if $xd=0$ for all
$d\in D$, taking $d=x^*$ yields $xx^*=0$, whence
$(\Tr\otimes\tau)(x^*x)=(\Tr\otimes\tau)(xx^*)=0$ and therefore $x=0$ by
positivity. Hence $D$ is isomorphic to a finite-dimensional $C^*$-algebra,
and so is a finite direct sum of matrix algebras with their standard
conjugate-transpose involutions. In particular, $D$ has its own
self-adjoint identity $1_D$, and the cocenter of each matrix block is
one-dimensional and spanned by the class of any rank-one orthogonal
projection.
\end{proof}

We emphasize that $D$ is not required to contain the identity of
$M_n(A)$; its own identity $1_D$ is a self-adjoint projection in $M_n(A)$.

\subsection{}
Let $K_0(A)$ be the algebraic Grothendieck group of finitely generated
projective left $A$-modules, and let $\overline A=A/[A,A]$ be the
cocenter of $A$. If a finitely generated projective left $A$-module $P$
is represented by an idempotent $p=(p_{ij})\in M_n(A)$, not necessarily
self-adjoint, its \emph{Hattori--Stallings trace} is
\begin{equation}\label{pre:hs}
 \HS_A(P)=\left[\sum_{i=1}^n p_{ii}\right]\in\overline A.
\end{equation}
Realize $P$ as $A^np$, where the free left module $A^n$ consists of row
vectors and $p$ acts by right multiplication. For any finite-dimensional
left $A$-module $T$, the identification $\Hom_A(A^n,T)\cong T^n$ maps
$\Hom_A(P,T)$ onto $pT^n$. Since $p$ is idempotent, this yields
\begin{equation}\label{pre:rank}
 \langle P,T\rangle:=\dim\Hom_A(P,T)
   =\Tr_{T^n}(p)
   =\Tr_T\bigl(\HS_A(P)\bigr),
\end{equation}
where the subscript on $\Tr$ specifies the representation in which the
trace is computed. Both sides of~\eqref{pre:rank} are additive in $P$
and $T$, and we extend the pairing complex-linearly when needed.

\begin{definition}\label{pre:rank-condition}
We say that a unital $*$-algebra $A$ satisfies the
\emph{rank-generation condition} on a class $\mathcal T$ of
finite-dimensional left $A$-modules if, for every $P\in K_0(A)$, there
exist finitely many self-adjoint projections $p_j\in M_{n_j}(A)$ and
scalars $c_j\in\C$ such that
\begin{equation}\label{pre:rank-condition-eq}
 \langle P,T\rangle
    =\sum_j c_j\Tr_{T^{n_j}}(p_j)
       \qquad(T\in\mathcal T).
\end{equation}
\end{definition}

Theorem~\ref{crit:unitarity} applies this condition to irreducible
tempered modules. Since both sides of~\eqref{pre:rank-condition-eq} are
additive in short exact sequences in $T$, the same projections and
coefficients remain valid for every finite-length module whose
irreducible constituents belong to $\mathcal T$. In particular, testing
all irreducible tempered modules is equivalent to testing all
finite-dimensional $*$-representations of $C_r^*(A)$, as each such
representation is a finite direct sum of irreducibles. See
Remark~\ref{pre:global-generation} for the geometric significance of
this condition.

\begin{lemma}\label{pre:matrix-invariance}
Let $A$ be a unital $*$-algebra and let $d\ge 1$. Then $A$ satisfies the
rank-generation condition on a class $\mathcal T$ of finite-dimensional
left $A$-modules if and only if $M_d(A)$ satisfies it on the corresponding
class of $M_d(A)$-modules. The rank-generation condition is likewise
preserved by $*$-isomorphisms on corresponding classes of
finite-dimensional modules. In particular, these statements hold on
irreducible tempered modules for matrix algebras and trace-compatible
$*$-isomorphisms.
\end{lemma}
\begin{proof}
Put $B=M_d(A)$. Standard Morita equivalence sends $T$ to $T^d$ and
identifies $K_0(A)$ with $K_0(B)$, preserving the rank
pairing~\eqref{pre:rank}. Every self-adjoint projection in $M_n(B)$ is
simultaneously a self-adjoint projection in $M_{nd}(A)$, with the same
trace on $(T^d)^n=T^{nd}$. Conversely, any self-adjoint projection in
$M_m(A)$ can be embedded in $M_{nd}(A)=M_n(B)$ for $nd\ge m$ by adjoining
zero rows and columns without changing its rank on any module. This
establishes both directions of the equivalence between $A$ and $M_d(A)$.
Moreover, $C_r^*(B)=M_d(C_r^*(A))$, so the equivalence identifies the
irreducible tempered modules on both sides. A $*$-isomorphism carries
self-adjoint projections to self-adjoint projections and, when
trace-compatible, extends to the reduced completions. Finally, the matrix
trace identifies the spans of self-adjoint projection classes in
$\overline A$ and $\overline B$, just as it identifies their
Hattori--Stallings images.
\end{proof}

\subsection{The compact cocenter and ordinary characters}
Let $G_c$ denote the set of compact elements of $G$, namely the elements
that generate a relatively compact subgroup. Let
$C_c^\infty(G_c)\subset\cH(G)$ be the subspace of locally constant,
compactly supported functions supported in $G_c$, and define the
\emph{compact cocenter} of $G$ by
\begin{equation}\label{comp:compact-cocenter}
 \overline{\cH}_c(G)
   =\operatorname{im}\bigl(C_c^\infty(G_c)\longrightarrow
                  \overline{\cH}(G)\bigr).
\end{equation}
For a type algebra $A=\cH_\rho$ or $A=A_e$, the Bernstein summand
algebra $\cH(G,\mathfrak S)=z_{\mathfrak S}\cH(G)$ is Morita equivalent
to $A$, and the induced isomorphism of cocenters identifies $\overline A$
with $z_{\mathfrak S}\overline{\cH}(G)$.

Let $K_0(G)$ be the Grothendieck group of compact projective objects in
the category of smooth $G$-representations---that is, finitely generated
projective modules over $\cH(G)$. The Hattori--Stallings trace $\HS_G$
of such a module is defined by choosing a sufficiently small compact open
subgroup $J$ and representing the projective by a matrix idempotent over
the unital algebra of $J$-bi-invariant functions in $\cH(G)$.

\begin{lemma}\label{pre:compact-tests}
For a compact open subgroup $K\subset G$ and $\tau\in\Irr(K)$, put
\begin{align}
 c_{K,\tau}
   =\HS_G(\cInd_K^G\tau)
   &=\frac{[e_{K,\tau}]}{\dim\tau},\label{pre:compact-test}\\
 e_{K,\tau}(k)
   &=\frac{\dim\tau}{\operatorname{vol}(K)}
       \Tr\tau(k^{-1})\,1_K(k).\notag
\end{align}
The classes $c_{K,\tau}$ span $\overline{\cH}_c(G)$. Moreover, for every
admissible representation $V$ of $G$,
\begin{equation}\label{pre:ordinary-evaluation}
 \Tr_V(c_{K,\tau})=\dim\Hom_K(\tau,V).
\end{equation}
\end{lemma}
\begin{proof}
The module $\cH(G)e_{K,\tau}$ is the direct sum of $\dim\tau$ copies of
$\cInd_K^G\tau$. Additivity of the Hattori--Stallings trace therefore
yields~\eqref{pre:compact-test}, and Frobenius reciprocity
gives~\eqref{pre:ordinary-evaluation}.

To prove the spanning claim, observe that every compact element $g\in G_c$
lies in a compact open subgroup: the closure $Z$ of $\langle g\rangle$ is
compact, so any compact open subgroup has only finitely many
$Z$-conjugates; their intersection $J_0$ is open and normalized by $Z$,
making $ZJ_0$ a compact open subgroup containing $g$. Covering the
compact support of $f\in C_c^\infty(G_c)$ by finitely many such subgroups
writes $f$ as a finite sum of functions supported in compact open
subgroups $K$. Each summand belongs to the finite-dimensional quotient
algebra $\cH(K/J)$ for some open normal subgroup $J\subset K$. The
cocenter of $\cH(K/J)$ is spanned by the central idempotents $e_{K,\tau}$
with $\tau$ trivial on $J$, whose images in $\overline{\cH}_c(G)$ are
scalar multiples of $c_{K,\tau}$.
\end{proof}

For an admissible representation $(\pi,V)$ of $G$, define its
\emph{compact character} to be the linear functional
\begin{equation}\label{pre:compact-character}
 \Theta_V^c:\overline{\cH}_c(G)\longrightarrow\C,
 \qquad [f]\longmapsto\Tr_\pi(f),
\end{equation}
which is simply the restriction of the Harish-Chandra distribution
character to the compact cocenter. Writing
$m_K(V)(\tau)=\dim\Hom_K(\tau,V)$ for the $K$-character of $V$,
equation~\eqref{pre:ordinary-evaluation} reads
$m_K(V)(\tau)=\Theta_V^c(c_{K,\tau})$, so the functional $\Theta_V^c$
encodes all $K$-characters simultaneously across all compact open
subgroups $K$.

\begin{proposition}\label{comp:hs}
The Hattori--Stallings map satisfies
\begin{equation}\label{comp:global-hs}
 \HS_G\bigl(K_0(G)\otimes\C\bigr)=\overline{\cH}_c(G).
\end{equation}
The compact cocenter is stable under Bernstein projections, and under the
Morita identification $\overline A\simeq z_{\mathfrak S}\overline{\cH}(G)$,
\begin{equation}\label{comp:block-hs}
 \HS_A\bigl(K_0(A)\otimes\C\bigr)=z_{\mathfrak S}\overline{\cH}_c(G).
\end{equation}
\end{proposition}
\begin{proof}
The inclusion from left to right in~\eqref{comp:global-hs} is the
abstract Selberg principle; we use the formulation
in~\cite[Theorem~6.1 in the arXiv version]{CH21}, which holds over any
nonarchimedean local field $F$ with complex coefficients. The reverse
inclusion follows from Lemma~\ref{pre:compact-tests}, since
$c_{K,\tau}=\HS_G(\cInd_K^G\tau)$.

A Bernstein projector $z_{\mathfrak S}$ is an exact categorical
direct-summand projection that commutes with arbitrary direct sums. It
therefore preserves compact projectives, and naturality of the
Hattori--Stallings trace gives $z_{\mathfrak S}\HS_G(P)=\HS_G(z_{\mathfrak S}P)$.
Combined with~\eqref{comp:global-hs}, this shows that
$\overline{\cH}_c(G)$ is stable under $z_{\mathfrak S}$. Finally, the
type equivalence preserves compact projectives and is compatible with
Hattori--Stallings traces under the identification of cocenters;
applying it to the $\mathfrak S$-summand gives~\eqref{comp:block-hs}.
\end{proof}

\begin{definition}\label{comp:transported}
The \emph{compact cocenter} of $A$ is the subspace
\[
 C_c^G(A)=\HS_A\bigl(K_0(A)\otimes_{\Z}\C\bigr)\subset\overline A.
\]
By Proposition~\ref{comp:hs}, it corresponds to
$z_{\mathfrak S}\overline{\cH}_c(G)$ under the Morita identification
$\overline A\simeq z_{\mathfrak S}\overline{\cH}(G)$.

For a matrix $d=(d_{ij})\in M_n(A)$, define its \emph{matrix trace} in
the cocenter by
\[
 \operatorname{tr}_{\mathrm{mat}}(d)
    =\left[\sum_{i=1}^n d_{ii}\right]\in\overline A,
\]
and set
\[
 C_{\mathrm{fd}}(A)=\operatorname{span}_{\C}
 \bigl\{\operatorname{tr}_{\mathrm{mat}}(p):
 p\in M_n(A),\ p^2=p=p^*,\ n\ge1\bigr\}\subset\overline A.
\]
\end{definition}

Equivalently, $C_{\mathrm{fd}}(A)$ is the span of the matrix traces of
elements belonging to finite-dimensional $*$-subalgebras
$D\subset M_n(A)$: the matrix trace on $D$ factors through $D/[D,D]$,
which is spanned by self-adjoint projection classes by
Lemma~\ref{pre:finite-positive}, and conversely every self-adjoint
projection $p\in M_n(A)$ lies in the one-dimensional $*$-subalgebra
$\C p$. Since $C_c^G(A)$ is spanned by the matrix traces of arbitrary
idempotents in $M_n(A)$, we always have
\[
 C_{\mathrm{fd}}(A)\subseteq C_c^G(A).
\]

\begin{remark}[Compact induction and rank generation]\label{pre:global-generation}
By Bartels--L\"uck~\cite[Corollary~1.2]{BL23}, compact inductions of
irreducible smooth representations of compact open subgroups generate
$K_0(G)$ over $\Z$; Dat, following Bernstein, earlier established
rational generation when $\operatorname{char}F=0$
\cite[Corollary~4.22]{Dat00}. By Lemma~\ref{pre:compact-tests}, these
generators are represented by modules $\cH(G)p_j$ with $p_j$ self-adjoint
projections in the group algebras of finite quotients of compact open
subgroups; taking Hattori--Stallings traces yields another proof
of~\eqref{comp:global-hs}.

Passing to the type algebra $A=e\cH(G)e$ sends these generators to the
finitely generated projective $A$-modules $e\cH(G)p_j$. Rank generation
asks for their ranks on the specified modules to be linear combinations
of ranks of self-adjoint matrix projections over $A$. Simply multiplying
on both sides by $e$ gives $ep_je\in A$, which need not be idempotent
even though $p_j$ is a projection.
\end{remark}

\subsection{}
We fix our conventions for Hermitian forms: all Hermitian forms are
linear in the first variable and conjugate-linear in the second. A form
on a $G$-representation, or on a module over a $*$-algebra, is
\emph{invariant} if
\[
 \langle av,w\rangle=\langle v,a^*w\rangle.
\]
A representation is \emph{Hermitian} if it admits a nondegenerate
invariant Hermitian form, and \emph{unitary} if it admits a positive
definite one. We use the signature ring of~\cite{ALTV},
\begin{equation}\label{sig:ring}
 \Wsig=\Z[s]/(s^2-1),\qquad
 \Wsig_\C=\C\otimes_\Z\Wsig=\C[s]/(s^2-1),
\end{equation}
where $1$ and $s$ represent the classes of the positive and negative
one-dimensional Hermitian spaces, respectively. Thus a finite-dimensional
nondegenerate Hermitian form with $a$ positive and $b$ negative
directions has signature $\sig=a+bs\in\Wsig$.

\section{Compact signature characters}\label{sig:section}\label{sec:signatures}

Retain the conventions of Section~\ref{sec:preliminaries}. Fix a finite
set $\mathfrak S\subset\mathfrak B(G)$ of Bernstein components and a
self-adjoint special idempotent $e\in\cH(G)$ selecting $\mathfrak S$;
such an idempotent is obtained by summing the mutually orthogonal special
idempotents for the individual components provided
by~\cite[\S3.6, Proposition~(1)]{BHK}. Put $A=e\cH(G)e$. Then
\eqref{pre:morita} gives the equivalence $V\mapsto eV$ from
$\mathcal C^{\mathfrak S}(G)$ to the category of unital left $A$-modules,
with inverse $\cH(G)e\otimes_A-$~\cite{BK,BHK}.

In this section we construct the compact signature character
$\operatorname{Sig}_{V,h}:\overline{\cH}_c(G)\to\Wsig_\C$ for any
finite-length admissible Hermitian representation $(V,h)$, establish its
tempered expansion, and verify that it evaluates signatures on all
self-adjoint matrix projections over $A$.

\subsection{}
Let $V$ be an admissible smooth representation of $G$. For any
self-adjoint projection $p\in M_n(\cH(G))$, put $m_p(V)=\dim pV^n$. If
$V$ carries a nondegenerate invariant Hermitian form $h$, define
\[
 \sig_p(V,h)=\sig\bigl(h^{\oplus n}|_{pV^n}\bigr)\in\Wsig.
\]
Since the entries of $p$ are bi-invariant under some compact open
subgroup $J$, the subspace $pV^n\subset(V^J)^n$ is finite-dimensional.
Moreover, because $p=p^*$, its image $pV^n$ and kernel $(1-p)V^n$ are
orthogonal with respect to $h^{\oplus n}$, so the restricted form is
nondegenerate. We suppress $h$ from the notation when the form is
understood.

For a compact open subgroup $K\subset G$ and $\tau\in\Irr(K)$, fix a
positive definite invariant Hermitian form on $\tau$. The isotypic
decomposition $V[\tau]=\tau\otimes\Hom_K(\tau,V)$ then induces a
nondegenerate Hermitian form on the multiplicity space $\Hom_K(\tau,V)$.
Its dimension $m_K(V)(\tau)$ and signature $\sig_K(V,h)(\tau)$ coincide
with $m_p(V)$ and $\sig_p(V,h)$ for any minimal self-adjoint projection
$p$ in the $\tau$-block of $\cH(K)$. The function
$\tau\mapsto\sig_K(V,h)(\tau)$ is the \emph{signature $K$-character} of
$(V,h)$.

Similarly, let $D\subset M_n(A)$ be a finite-dimensional $*$-subalgebra.
By Lemma~\ref{pre:finite-positive}, every simple $D$-module $E$ admits a
positive definite invariant Hermitian form. If $p$ is a minimal
self-adjoint projection in the matrix block of $E$, then
$pV^n=p(eV)^n$, and the dimension and signature of the multiplicity space
$\Hom_D(E,1_D(eV)^n)$ are again given by $m_p(V)$ and $\sig_p(V,h)$.

\subsection{}
We use the Hermitian Grothendieck group of~\cite[\S15]{ALTV} for
finite-length admissible smooth $G$-representations, following an
argument going back to Vogan~\cite[Lemma~3.9]{Vogan}.

Write $V^h$ for the smooth Hermitian dual of $V$. For a finite-length
admissible representation $Y$, let $\operatorname{Hyp}(Y)=Y\oplus Y^h$
equipped with its standard hyperbolic form. Following
\cite[Definition~15.5]{ALTV}, let $R^h(G)$ be the abelian group
generated by isometry classes of finite-length admissible representations
with nondegenerate invariant Hermitian forms, modulo $[0]=0$ and the
relations
\begin{equation}\label{sig:hermitian-relation}
 [V]=[U/R]+[U^\perp/R]+[\operatorname{Hyp}(R)],
 \qquad R=U\cap U^\perp,
\end{equation}
for all $G$-invariant subspaces $U\subset V$, where the quotients carry
the induced nondegenerate forms. Tensoring with finite-dimensional
Hermitian vector spaces makes $R^h(G)$ a $\Wsig$-module.

For each Hermitian irreducible representation $L$, fix a nondegenerate
invariant form $h_L$. Iterating~\eqref{sig:hermitian-relation}, as in
\cite[Proposition~15.10]{ALTV}, expresses every $[V]\in R^h(G)$ as a
finite $\Wsig$-linear combination of the classes $[L,h_L]$ together with
hyperbolic classes attached to non-Hermitian irreducibles. Indeed, choose
an irreducible submodule $L\subset V$: if the restriction of the form to
$L$ is nonzero, it is nondegenerate and $V=L\oplus L^\perp$; if it is
zero, $L$ is isotropic and~\eqref{sig:hermitian-relation} gives
$[V]=[L^\perp/L]+[\operatorname{Hyp}(L)]$. In either case the remaining
Hermitian module has strictly smaller length, and whenever $L$ is
Hermitian one has $[\operatorname{Hyp}(L)]=(1+s)[L,h_L]$.

For each self-adjoint projection $p\in M_n(\cH(G))$, the functor
$V\mapsto pV^n$ is exact and, because $p=p^*$, commutes with Hermitian
duality. On its image,~\eqref{sig:hermitian-relation} reduces to the
standard decomposition of a finite-dimensional Hermitian space along an
isotropic subspace~\cite[Proposition~15.3]{ALTV}. Consequently, $\sig_p$
respects~\eqref{sig:hermitian-relation} and satisfies
\begin{equation}\label{sig:hyperbolic-test}
 \sig_p(\operatorname{Hyp}(Y))=(1+s)m_p(Y).
\end{equation}

\subsection{Ordinary multiplicities}
\begin{proposition}\label{sig:multiplicity}
For every finite-length $V\in\mathcal C^{\mathfrak S}(G)$, there exist
irreducible tempered representations $T_i$ in the Bernstein components of
$V$ and integers $c_i\in\Z$ such that
\begin{equation}\label{sig:ordinary-global}
 \Theta_V^c=\sum_i c_i\Theta_{T_i}^c,\qquad
 m_p(V)=\sum_i c_i m_p(T_i)
\end{equation}
for every self-adjoint matrix projection $p$ over $\cH(G)$.
\end{proposition}

\begin{proof}
When $V$ is irreducible, \cite[Lemma~2.4]{Ciu18} supplies a single
integral tempered expansion valid for all compact-open multiplicities
$m_K(V)(\tau)$. Since the classes $c_{K,\tau}$ span $\overline{\cH}_c(G)$
by Lemma~\ref{pre:compact-tests}, this yields the compact character
identity in~\eqref{sig:ordinary-global}, and additivity extends it to all
finite-length representations. For any self-adjoint projection
$p=(p_{kl})\in M_n(\cH(G))$, the Hattori--Stallings class
$[\sum_{k=1}^n p_{kk}]$ belongs to $\overline{\cH}_c(G)$ by the abstract
Selberg principle (Proposition~\ref{comp:hs}), and its trace on any
admissible representation $W$ is $\dim pW^n=m_p(W)$. Evaluating the
character identity at this class gives the second equality
in~\eqref{sig:ordinary-global}.
\end{proof}

\subsection{}
Fix a minimal parabolic subgroup of $G$ and a Weyl-invariant inner
product on the real character space of its Levi factor; we identify the
real character spaces of all standard Levi subgroups with subspaces of
this space. For a standard parabolic subgroup $P=MN$, an irreducible
tempered representation $\sigma$ of $M$, and a strictly $P$-dominant real
exponent $\nu$, denote by $J(P,\sigma,\nu)$ the Langlands quotient of the
normalized parabolic induction $i_P^G(\sigma\otimes\nu)$. For
$V=J(P,\sigma,\nu)$, write $\lambda_V=\nu$ for its real Langlands
exponent. In the Langlands order, $\nu'\leq\nu$ means that $\nu-\nu'$ is
a nonnegative linear combination of simple roots.

\begin{lemma}\label{sig:height-drop}
For each Bernstein component $\mathfrak s\in\mathfrak B(G)$, there exists
$\delta_{\mathfrak s}>0$ such that whenever $J(P,\sigma,\nu)$ belongs to
$\mathfrak s$ and $J(P',\sigma',\nu')$ is any other irreducible
constituent of $i_P^G(\sigma\otimes\nu)$, one has
\begin{equation}\label{sig:squared-drop}
 \|\nu'\|^2\leq\|\nu\|^2-\delta_{\mathfrak s}.
\end{equation}
\end{lemma}

\begin{proof}
Let $\xi_\sigma$ denote the real exponent of the supercuspidal support of
$\sigma$, measured from a unitary supercuspidal representative; it is
well-defined up to the Weyl group of $M$. Because $\sigma$ has unitary
central character, the projection of $\xi_\sigma$ onto the real character
space of $M$ vanishes, so $\xi_\sigma\perp\nu$. Since $J(P,\sigma,\nu)$
and $J(P',\sigma',\nu')$ share the same supercuspidal support up to
$G$-conjugacy, equating squared norms of their supercuspidal support
exponents gives
\[
 \|\nu\|^2-\|\nu'\|^2
   =\|\xi_{\sigma'}\|^2-\|\xi_\sigma\|^2>0.
\]
Indeed, $\nu'<\nu$ by the Langlands classification and
$(\nu',\nu-\nu')\geq0$ by dominance (cf.~\cite[Lemma~2.12]{Sol09}).

Up to $G$-conjugacy and unitary unramified twist, only finitely many
square-integrable induction data yield tempered representations in
$\mathfrak s$~\cite[\S2.2 and Lemma~2.17]{Sol09}. Every tempered
constituent of $i_P^G\sigma$ lies in $\mathfrak s$ and has real support
norm $\|\xi_\sigma\|$, which is constant on each of these finitely many
families. Thus the values $\|\xi_{\sigma'}\|^2$ and $\|\xi_\sigma\|^2$
belong to a fixed finite subset of $\R_{\ge0}$ depending only on
$\mathfrak s$. Taking $\delta_{\mathfrak s}$ to be the smallest positive
difference between two elements of this finite set (or any positive
number if no two distinct values occur) yields~\eqref{sig:squared-drop}.
\end{proof}

\subsection{Deformation to the tempered endpoint}
Let $(V,h)$ be a nontempered Hermitian Langlands quotient
$V=J(P,\sigma,\nu)$ in $\mathcal C^{\mathfrak S}(G)$. For $0\leq t\leq1$,
put $I_t=i_P^G(\sigma\otimes t\nu)$, where $t\nu$ denotes the unramified
character of $M$ with real exponent $t\nu$. Choose a special maximal
compact subgroup $K_{\mathrm{sp}}$ in good position with respect to $M$,
so that $G=PK_{\mathrm{sp}}$ and the compact realizations of all $I_t$
share a common vector space $X$ with a fixed $K_{\mathrm{sp}}$-action.

Given an analytic family of Hermitian forms $B_t$ on $X$ defined near
$t_0$, let $X_{t_0}^j$ consist of the values $x(t_0)$ of analytic
sections $x(t)$ (each taking values in a fixed finite-dimensional
subspace of $X$) such that $B_t(x(t),y)$ vanishes to order at least $j$
at $t_0$ for every $y\in X$. Set $Y_{t_0}^j=X_{t_0}^j/X_{t_0}^{j+1}$.
For $\bar x,\bar y\in Y_{t_0}^j$, lift representatives in $X_{t_0}^j$ to
analytic sections $x(t),y(t)$ satisfying this order-$j$ vanishing
condition; as in~\cite[(2.14)]{Ciu18}, the leading Hermitian form on
$Y_{t_0}^j$ is
\[
 B^{(j)}(\bar x,\bar y)=\lim_{t\to t_0}(t-t_0)^{-j}B_t(x(t),y(t)).
\]

\begin{proposition}\label{sig:deformation}
There exists an analytic family of invariant Hermitian forms $B_t$ on
$I_t$ (defined on an open neighborhood of $[0,1]$) with only finitely
many degeneracy points in $[0,1]$, such that for $t>0$ the quotient of
$I_t$ by $\operatorname{rad}(B_t)$ is $J(P,\sigma,t\nu)$, and the
quotient form at $t=1$ is $h$. At each $t_0\in[0,1]$, the subspaces
$X_{t_0}^j$ form a finite $G$-stable filtration whose restriction to the
invariants of any compact open subgroup $J\subset K_{\mathrm{sp}}$ is the
Jantzen filtration for $B_t|_{X^J}$:
\begin{equation}\label{sig:invariant-filtration}
 (X_{t_0}^j)^J=(X^J)_{t_0}^j.
\end{equation}
The leading forms $B^{(j)}$ on $Y_{t_0}^j$ are nondegenerate and
$G$-invariant. Moreover, for every self-adjoint projection
$p\in M_n(\cH(G))$, the one-sided signatures satisfy
\begin{align}
 \sig_p(I_{t_0+},B)&=\sum_{j\geq0}\sig_p(Y_{t_0}^j,B^{(j)})
       &&(0\leq t_0<1),\label{sig:jantzen-plus}\\
 \sig_p(I_{t_0-},B)&=\sum_{j\geq0}s^j\sig_p(Y_{t_0}^j,B^{(j)})
       &&(0<t_0\leq1).\label{sig:jantzen-minus}
\end{align}
In particular, there exist irreducible tempered representations $T_i$ in
the Bernstein component of $V$ and coefficients $w_i\in\Wsig$,
independent of $p$, such that
\begin{equation}\label{sig:endpoint}
 \sig_p(I_{0+},B)=\sum_i w_i m_p(T_i).
\end{equation}
\end{proposition}

\begin{proof}
Since $V=J(P,\sigma,\nu)$ is Hermitian, the Langlands classification
supplies an element $w\in N_G(M)/M$ with ${}^w\sigma\simeq\sigma$ and
$w\nu=-\nu$. We make explicit the phase normalization in the construction
of the Hermitian form from~\cite[\S5]{BM89} and~\cite[\S2.3]{Ciu18}.
Represent $w$ by $n\in N_G(M)\cap K_{\mathrm{sp}}$. Because $\nu$ is
strictly $P$-dominant, $n$ interchanges $P$ and its opposite $\bar P$,
and $n^2\in M\cap K_{\mathrm{sp}}$. Choose a unitary operator $T$ on the
space of $\sigma$ with $T\sigma(m)T^{-1}=\sigma(nmn^{-1})$. By Schur's
lemma, $\sigma(n^2)^{-1}T^2$ is a unit scalar; adjusting $T$ by a square
root of its inverse once, we achieve $T^2=\sigma(n^2)$. The unitary
operator $(R_nf)(k)=Tf(n^{-1}k)$ then interchanges the compact
realizations for $P$ and $\bar P$ and satisfies $R_n^2=1$.

For $t>0$, the standard intertwining operator
$J_t=J_{\bar P\mid P}(\sigma\otimes t\nu)$ converges absolutely and
depends holomorphically on $t$, because $\sigma$ is
tempered~\cite[Proposition~IV.2.1]{Wald}. With compatible Haar measures,
the adjoint formula~\cite[\S IV.1, (11)]{Wald} and conjugation by $n$
give
\[
 J_t^*=J_{P\mid\bar P}(\sigma\otimes(-t\nu))=R_nJ_tR_n.
\]
Hence $R_nJ_t$ is self-adjoint and intertwines $I_t$ with its Hermitian
dual $i_P^G(\sigma\otimes(-t\nu))$. Using the $K_{\mathrm{sp}}$-invariant
inner product $\langle\cdot,\cdot\rangle_X$ on the compact realization,
we obtain an invariant Hermitian form
$B_t(x,y)=\langle R_nJ_t x,y\rangle_X$. For $t>0$, its radical is
$\ker J_t$ and the image of $J_t$ is the Langlands quotient
$J(P,\sigma,t\nu)$~\cite[Corollary~3.2]{Konno}. A fixed nonzero real
rescaling ensures that the quotient form at $t=1$ coincides with $h$.

As a rational family on the unramified character variety of $M$, the
intertwining operators on the compact realization admit a common regular
scalar denominator that is nonzero in the convergence domain (in
particular, for all sufficiently large $t>0$ on the
ray)~\cite[\S IV.1, Theorem~IV.1.1]{Wald}. Restricting this denominator to
the exponential ray $t\mapsto t\nu$ produces a nonzero real-analytic
function of $t$ whose order of vanishing at $t=0$ is finite, say
$N\geq0$. Multiplying $B_t$ by $t^N$ clears any pole at $t=0$ uniformly
on every compact-open fixed space $X^J$, yielding a real-analytic family
on a neighborhood of $[0,1]$ on each $X^J$ without changing the
signatures for $t>0$ or the quotient form $h$ at $t=1$.

Let $A_M$ be the split component of the center of $M$. Since $\nu$ is
strictly $P$-dominant, it pairs nontrivially with every relative coroot
of $(G,A_M)$, so Konno's irreducibility theorem~\cite[Theorem~4.2]{Konno}
implies that $I_t$ is irreducible---and hence $B_t$ is nondegenerate---for
all sufficiently small $t>0$. Choose a compact open subgroup
$J_0\subset K_{\mathrm{sp}}$ such that $e=e_{J_0}ee_{J_0}$, where $e_J$
denotes normalized averaging over $J$. As $t$ varies, the supercuspidal
support of $I_t$ moves only by an unramified twist, so every constituent
of $I_t$ lies in the Bernstein component of $V$; thus $e$, and hence
$e_{J_0}$, acts nontrivially on every nonzero submodule of $I_t$. Since
$e_{J_0}$ is self-adjoint,
$\operatorname{rad}(B_t|_{X^{J_0}})=(\operatorname{rad} B_t)^{J_0}$. The
determinant of $B_t$ on the finite-dimensional space $X^{J_0}$ is
analytic near $[0,1]$ and nonzero for small $t>0$, so its finitely many
zeros in $[0,1]$ detect all degeneracy points of $B_t$.

For each $g\in G$ and $y\in X$, the action $I_t(g^{-1})y$ depends
analytically on $t$ within a fixed finite-dimensional subspace of $X$
(namely $X^{J'}$ for a compact open $J'\subset K_{\mathrm{sp}}$ fixing
$y$ and normalized appropriately under the $g$-action). By invariance,
$B_t(I_t(g)x(t),y)=B_t(x(t),I_t(g^{-1})y)$, which establishes
$G$-stability of the filtration $X_{t_0}^j$. Averaging a witnessing
section over a compact open subgroup $J\subset K_{\mathrm{sp}}$ gives
$(X_{t_0}^j)^J\subseteq(X^J)_{t_0}^j$; conversely, a $J$-fixed section
pairs with any $y\in X$ identically to its pairing with $e_Jy\in X^J$,
proving~\eqref{sig:invariant-filtration}. On the finite-dimensional space
$X^J$, the elementary divisors of the generically nondegenerate analytic
Hermitian matrix $B_t|_{X^J}$ show that the leading form $B^{(j)}$ on
$(X^J)_{t_0}^j$ is independent of the chosen lifts and has radical
$(X^J)_{t_0}^{j+1}$, proving that $B^{(j)}$ is nondegenerate on
$Y_{t_0}^j$. Moreover, $\bigcap_j(X^J)_{t_0}^j=0$ for every $J$, and the
$G$-stable filtration $X_{t_0}^j$ stabilizes in finitely many steps since
$I_{t_0}$ has finite length; hence $X_{t_0}^j=0$ for sufficiently large
$j$.

Finally, choose $J\subset K_{\mathrm{sp}}$ small enough that all entries
of $p\in M_n(\cH(G))$ are bi-$J$-invariant. On $(X^J)^n$, the projection
$p$ acts by an analytic family of idempotents $p_t$ whose image and
kernel form orthogonal analytic subbundles for $B_t^{\oplus n}$.
Projecting sections onto the image identifies the $j$th Jantzen
filtration subspace of the image bundle with $p_{t_0}(X_{t_0}^j)^n$,
carrying the restricted leading form. Diagonalizing the Hermitian form on
the image bundle over the ring of real-analytic germs at $t_0$, the sign
of a diagonal term of vanishing order $j$ changes by $(-1)^j$ when
crossing from the right of $t_0$ to the left; this
yields~\eqref{sig:jantzen-plus} and~\eqref{sig:jantzen-minus}. At the
tempered endpoint $t_0=0$, every irreducible constituent of
$I_0=i_P^G\sigma$ is tempered. Applying the Hermitian Grothendieck
relations~\eqref{sig:hermitian-relation} and~\eqref{sig:hyperbolic-test}
to the graded pieces $Y_0^j$ in~\eqref{sig:jantzen-plus}
gives~\eqref{sig:endpoint}.
\end{proof}

\begin{theorem}[The compact signature character]\label{sig:theorem}
Let $V\in\mathcal C^{\mathfrak S}(G)$ be irreducible and equipped with a
nondegenerate invariant Hermitian form $h$. There exists a unique linear
functional
\begin{equation}\label{sig:global-functional}
 \operatorname{Sig}_{V,h}:\overline{\cH}_c(G)\longrightarrow\Wsig_\C
\end{equation}
such that, for every compact open subgroup $K\subset G$ and every
$\tau\in\Irr(K)$,
\begin{equation}\label{sig:global-K}
 \operatorname{Sig}_{V,h}(c_{K,\tau})=\sig_K(V,h)(\tau).
\end{equation}
It admits a finite expansion
\begin{equation}\label{sig:global-expansion}
 \operatorname{Sig}_{V,h}=\sum_i(a_i+b_i s)\Theta_{T_i}^c,
 \qquad a_i,b_i\in\Z,
\end{equation}
where the $T_i$ are irreducible tempered representations in
$\mathcal C^{\mathfrak S}(G)$ equipped with positive definite invariant
forms.

Identify $\overline A$ with the Bernstein summand
$z_{\mathfrak S}\overline{\cH}(G)$ in $\overline{\cH}(G)$. For every
self-adjoint idempotent $p\in M_n(A)$, write $c_p=\HS_A(A^np)$, viewed as
an element of $\overline{\cH}_c(G)$ via Proposition~\ref{comp:hs}. Then
\begin{equation}\label{sig:projective-evaluation}
 \operatorname{Sig}_{V,h}(c_p)
       =\sig\bigl(p(eV)^n,h^{\oplus n}|_{p(eV)^n}\bigr).
\end{equation}
\end{theorem}

\begin{proof}
We first show that there exist integers $a_i,b_i$ and irreducible
tempered representations $T_i$ in the Bernstein component $\mathfrak s$
of $V$ such that, for every self-adjoint matrix projection $p$ over
$\cH(G)$,
\begin{equation}\label{sig:theorem-projection}
 \sig_p(V,h)=\sum_i(a_i+b_i s)m_p(T_i).
\end{equation}
We proceed by induction on the height
$\operatorname{ht}(V)=\lfloor\|\lambda_V\|^2/\delta_{\mathfrak s}\rfloor$,
where $\delta_{\mathfrak s}>0$ is the constant of
Lemma~\ref{sig:height-drop}. Tempered irreducibles satisfy
\eqref{sig:theorem-projection} immediately, with a single term having
coefficient $1$ or $s$ according to the sign of their invariant form.

Assume now that $V=J(P,\sigma,\nu)$ is nontempered, and let $B_t$ be the
analytic deformation of Proposition~\ref{sig:deformation}. Let
$0<t_1<\cdots<t_{r-1}<1$ be the interior degeneracy points of $B_t$, and
set $t_r=1$. For every $t>0$, the zeroth graded piece $Y_t^0$ is the
Langlands quotient $J(P,\sigma,t\nu)$, which occurs with multiplicity one
as a composition factor of $I_t$~\cite[proof of Lemma~2.11(c)]{Sol09}.
Consequently, every irreducible constituent $V'$ of $Y_t^k$ for $k>0$
differs from $J(P,\sigma,t\nu)$ and therefore satisfies
\[
 \|\lambda_{V'}\|^2
 \leq\|t\nu\|^2-\delta_{\mathfrak s}
 \leq\|\nu\|^2-\delta_{\mathfrak s}
\]
by Lemma~\ref{sig:height-drop}. In particular, if
$\operatorname{ht}(V)=0$ (that is, $0<\|\nu\|^2<\delta_{\mathfrak s}$),
then $\|\lambda_{V'}\|^2<0$ is impossible, so all higher graded pieces
$Y_{t_j}^k$ with $k>0$ vanish automatically.

Because $\sig_p(I_t,B_t)$ is constant between consecutive degeneracy
points, summing the jumps at $t_1,\dots,t_{r-1}$ from
\eqref{sig:jantzen-plus}--\eqref{sig:jantzen-minus} and subtracting the
higher graded pieces from~\eqref{sig:jantzen-minus} at $t=1$ yields the
telescoping recursion
\begin{equation}\label{sig:recursion}
 \sig_p(V)=\sig_p(I_{0+},B)
 +(1-s)\sum_{j=1}^{r-1}\sum_{k\text{ odd}}\sig_p(Y_{t_j}^k,B^{(k)})
 -\sum_{k>0}s^k\sig_p(Y_1^k,B^{(k)}).
\end{equation}
The endpoint term $\sig_p(I_{0+},B)$ is a finite $\Wsig$-linear
combination of tempered multiplicities by~\eqref{sig:endpoint}. Applying
the Hermitian composition-series decomposition to each graded piece
$Y_{t_j}^k$ ($k>0$), every Hermitian irreducible factor $V'$ has strictly
smaller height than $V$ (and none can occur when $\operatorname{ht}(V)=0$),
so the induction hypothesis applies to it; all hyperbolic terms are
expanded by~\eqref{sig:hyperbolic-test} and
Proposition~\ref{sig:multiplicity}. All constituents stay within
$\mathfrak s$, and the resulting coefficients are independent of $p$.
This establishes~\eqref{sig:theorem-projection}.

Now define $\operatorname{Sig}_{V,h}$ by~\eqref{sig:global-expansion}.
Taking $p$ to be a minimal self-adjoint projection in the $\tau$-block of
$\cH(K)$ in~\eqref{sig:theorem-projection} gives~\eqref{sig:global-K}.
Uniqueness follows because the classes $c_{K,\tau}$ span
$\overline{\cH}_c(G)$ (Lemma~\ref{pre:compact-tests}). Finally, for any
self-adjoint idempotent $p\in M_n(A)$, we have
$\Theta_{T_i}^c(c_p)=m_p(T_i)$ by~\eqref{pre:rank}, so evaluating
\eqref{sig:global-expansion} at $c_p$ yields
\eqref{sig:projective-evaluation}.
\end{proof}

\begin{corollary}\label{sig:global-properties}
The compact signature character $\operatorname{Sig}_{V,h}$ is supported
on the Bernstein summand of $V$, and its specialization at $s=1$ equals
$\Theta_V^c$. Write uniquely
\begin{equation}\label{sig:positive-negative}
 \operatorname{Sig}_{V,h}
       =\operatorname{Sig}_{V,h}^+
            +s\operatorname{Sig}_{V,h}^-,
 \qquad\operatorname{Sig}_{V,h}^{\pm}\in\overline{\cH}_c(G)^*.
\end{equation}
Then $h$ is positive definite if and only if $\operatorname{Sig}_{V,h}^-=0$.
\end{corollary}
\begin{proof}
The expansion~\eqref{sig:global-expansion} shows immediately that
$\operatorname{Sig}_{V,h}$ is supported on the Bernstein summand of $V$.
Evaluating at $c_{K,\tau}$ and setting $s=1$ sums the positive and
negative indices on $\Hom_K(\tau,V)$, giving $m_K(V)(\tau)=\Theta_V^c(c_{K,\tau})$;
Lemma~\ref{pre:compact-tests} then yields the equality on all of
$\overline{\cH}_c(G)$.

If $\operatorname{Sig}_{V,h}^-=0$, then evaluation at $c_{J,\mathbf{1}}$
shows that the nondegenerate restriction of $h$ to $V^J$ has zero
negative index, and is therefore positive definite, for every compact
open subgroup $J\subset G$. Since $V=\bigcup_J V^J$, the form $h$ is
positive definite on $V$. Conversely, if $h$ is positive definite, all
negative signature multiplicities vanish on every $c_{K,\tau}$, so
$\operatorname{Sig}_{V,h}^-=0$ by Lemma~\ref{pre:compact-tests}.
\end{proof}

The same construction extends verbatim to any finite-length admissible
Hermitian representation $(V,h)$: combining the Hermitian Grothendieck
decomposition with~\eqref{sig:hyperbolic-test} and
Proposition~\ref{sig:multiplicity} yields a simultaneous tempered
expansion, and the spanning property of Lemma~\ref{pre:compact-tests}
defines the unique functional $\operatorname{Sig}_{V,h}$. In particular,
$(V,h)\mapsto\operatorname{Sig}_{V,h}$ is $\Wsig$-linear with respect to
the Hermitian relations~\eqref{sig:hermitian-relation}.

\begin{remark}\label{sig:relation-to-earlier-signatures}
For any compact open subgroup $K$, evaluating $\operatorname{Sig}_{V,h}$
at the classes $c_{K,\tau}$ recovers the signature character theorem
of~\cite{Vogan,BM89,Ciu18}. Here we require the same tempered expansion
to hold simultaneously for all self-adjoint matrix projections.
Lemma~\ref{sig:height-drop} supplies the uniform drop in squared Langlands
norm needed for termination of the induction, and
Proposition~\ref{sig:deformation} extracts the initial signature even
when the intertwining form becomes degenerate at the tempered endpoint
$t=0$.
\end{remark}

\section{A projective rank criterion for unitarity}\label{crit:section}

We now connect the compact signature character of
Section~\ref{sec:signatures} to the rank-generation condition of
Definition~\ref{pre:rank-condition}. Keep $A=e\cH(G)e$ and the
equivalence~\eqref{pre:morita}.

\begin{lemma}\label{crit:hermitian-morita}
If $U$ is a finite-dimensional irreducible Hermitian $A$-module, then the
corresponding irreducible smooth representation $V=\cH(G)e\otimes_A U$
carries a unique nondegenerate invariant Hermitian form whose restriction
to $eV=U$ coincides with the given form on $U$.
\end{lemma}

\begin{proof}
For $h_1e,h_2e\in\cH(G)e$ and $u_1,u_2\in U$, set
\begin{equation}\label{crit:induced-form}
 \langle h_1e\otimes u_1,h_2e\otimes u_2\rangle_V
 =\langle e h_2^*h_1e\,u_1,u_2\rangle_U.
\end{equation}
The $*$-invariance of $\langle\cdot,\cdot\rangle_U$ implies that
\eqref{crit:induced-form} is balanced over $A$ in both tensor variables,
and hence defines a Hermitian, $\cH(G)$-invariant form on $V$ restricting
to $\langle\cdot,\cdot\rangle_U$ on $e\otimes U$. Its radical is a proper
$G$-invariant subspace of $V$, and therefore zero since $V$ is
irreducible. Conversely, any $\cH(G)$-invariant form extending
$\langle\cdot,\cdot\rangle_U$ must satisfy~\eqref{crit:induced-form} on
the spanning vectors $he\otimes u$, establishing uniqueness.
\end{proof}

\begin{theorem}\label{crit:unitarity}
Suppose that $A=e\cH(G)e$ satisfies the rank-generation condition of
Definition~\ref{pre:rank-condition} on the modules $eT$ as $T$ ranges
over the irreducible tempered representations in
$\mathcal C^{\mathfrak S}(G)$. Then the type equivalence~\eqref{pre:morita}
preserves unitarity of irreducible representations in both directions.
\end{theorem}

\begin{proof}
If $V$ is unitary, restricting a positive definite invariant form to
$eV$ immediately yields a positive definite invariant form on $eV$.
Conversely, let $U=eV$ be an irreducible unitary $A$-module, and equip
$V$ with the unique invariant Hermitian form $h$ extending a positive
definite form on $U$ (Lemma~\ref{crit:hermitian-morita}). Put
$S^-=\operatorname{Sig}_{V,h}^-$. For every self-adjoint projection
$p\in M_n(A)$, the restriction of $h^{\oplus n}$ to $pU^n$ is positive
definite, so~\eqref{sig:projective-evaluation} yields
\begin{equation}\label{crit:projection-vanishing}
 S^-(c_p)=0.
\end{equation}
By Theorem~\ref{sig:theorem}, we may write $S^-=\sum_i b_i\Theta_{T_i}^c$
with $T_i$ irreducible tempered in the Bernstein summand of $V$. For any
finitely generated projective $A$-module $P$, take the linear combination
with coefficients $b_i$ of the rank identity~\eqref{pre:rank-condition-eq}
evaluated at $eT_i$. Together with~\eqref{crit:projection-vanishing},
this gives
\begin{equation}\label{crit:all-projective-vanishing}
 S^-\bigl(\HS_A(P)\bigr)=\sum_j c_j S^-(c_{p_j})=0.
\end{equation}
By Proposition~\ref{comp:hs}, the classes $\HS_A(P)$ span the compact
cocenter of the Bernstein summand supporting $S^-$. Hence $S^-=0$, and
$h$ is positive definite by Corollary~\ref{sig:global-properties}.
\end{proof}

\begin{remark}\label{comp:generation}
For a type algebra $A$, rank generation on the modules $eT$ attached to
irreducible tempered representations in its Bernstein summand also
implies $C_c^G(A)=C_{\mathrm{fd}}(A)$. Indeed, for each finitely
generated projective $A$-module $P$, equation~\eqref{pre:rank-condition-eq}
produces a class $c_P\in C_{\mathrm{fd}}(A)$ with the same traces as
$\HS_A(P)$ on every tempered representation in the summand. Their
difference lies in the compact cocenter of the summand by
Proposition~\ref{comp:hs}; by Proposition~\ref{sig:multiplicity}, its
trace vanishes on every irreducible representation in the summand, so it
is zero by spectral density
\cite[Theorem~2.8 in the arXiv version]{CH21}, \cite{HL}. The proof of
Theorem~\ref{crit:unitarity} bypasses spectral density by applying the
rank identities directly.
\end{remark}

\section{Projective traces for virtually abelian extensions}\label{alg:section}\label{sec:algebra}

Let $A=R\rtimes_\mu\Omega$ be an affine crossed product as
in~\eqref{intro:crossed-product}. For any complex unital algebra $B$,
write $\mathcal P(B)=\HS_B(K_0(B)\otimes_\Z\C)\subset\overline B$ for
its projective trace image. For any subgroup $H\leq\Omega$, set
$A_H=R\rtimes_{\mu|_H}H$, and let $j_H:\overline{A_H}\to\overline A$ be
the linear map induced by the inclusion $A_H\hookrightarrow A$. Since
extension of scalars carries a matrix idempotent over $A_H$ to the same
matrix over $A$, we always have $j_H\mathcal P(A_H)\subseteq\mathcal P(A)$.

In this section we reduce the computation of $\mathcal P(A)$ to finite
cyclic subgroups of $\Omega$, and then describe $\mathcal P(A)$
explicitly using Theorem~\ref{rank:finite} (proved in
Section~\ref{sec:finite-factor}).

\subsection{Restriction and gradings}
Because the two products in a commutator of homogeneous elements
$a_\omega\in Ru_\omega$ and $b_\eta\in Ru_\eta$ lie in conjugate degrees
$\omega\eta$ and $\eta\omega$, the cocenter $\overline A$ decomposes as
the direct sum of subspaces indexed by the conjugacy classes
$[\omega]_\Omega$ in $\Omega$. Let $\operatorname{pr}_{[\omega]}$ denote
the projection of $\overline A$ onto the summand indexed by
$[\omega]_\Omega$.

\begin{lemma}\label{alg:restriction}
If $H\leq\Omega$ has finite index and $P$ is a finitely generated
projective left $A$-module, then for every $\omega\in\Omega$,
\begin{equation}\label{alg:restriction-eq}
 \operatorname{pr}_{[\omega]}j_H\HS_{A_H}(\operatorname{Res}_H P)
   =|(\Omega/H)^\omega|\,\operatorname{pr}_{[\omega]}\HS_A(P).
\end{equation}
\end{lemma}
\begin{proof}
Choose right coset representatives $\{t\}$ for $H\backslash\Omega$, so
that $\{u_t\}$ is a free left $A_H$-basis of $A$. Right multiplication
by a homogeneous element $a_\eta\in Ru_\eta$ has a nonzero diagonal entry
at the basis index $Ht$ precisely when $Ht\eta=Ht$, in which case that
diagonal entry is $u_ta_\eta u_t^{-1}\in A_H$ and maps under $j_H$ to the
class $[a_\eta]\in\overline A$. Inversion $Ht\mapsto t^{-1}H$ identifies
the right cosets fixed by right multiplication by $\eta$ with the left
coset fixed set $(\Omega/H)^\eta$. Applying this to the diagonal entries
of a matrix idempotent representing $P$, and observing that
$|(\Omega/H)^\eta|$ depends only on the $\Omega$-conjugacy class
$[\omega]_\Omega$ of $\eta$, gives~\eqref{alg:restriction-eq}.
\end{proof}

Next, consider any $\Q$-graded complex algebra, and let $\partial$ be its
Euler derivation, acting as multiplication by $q$ on the homogeneous
summand of degree $q\in\Q$. Applying $\partial$ entrywise to an
idempotent matrix $e=e^2$ gives $\partial e=(\partial e)e+e(\partial e)$;
multiplying on both sides by $e$ yields $e(\partial e)e=2e(\partial e)e$,
hence $e(\partial e)e=0$, and therefore
\[
 \partial e=(\partial e)e+e(\partial e)-2e(\partial e)e=[e,[e,\partial e]].
\]
Taking the matrix trace in the cocenter shows that
$\partial\operatorname{tr}_{\mathrm{mat}}(e)=0$, so every projective
Hattori--Stallings trace is concentrated in degree $0$. When the grading
is nonnegative ($\Z_{\ge0}$-graded), the degree-$0$ part $e_0$ of $e$ is
itself an idempotent, and $\operatorname{tr}_{\mathrm{mat}}(e)$ equals
the image of $\operatorname{tr}_{\mathrm{mat}}(e_0)$ from degree $0$.

\begin{lemma}\label{alg:permutation}
Let a finite group $C$ permute a $\Z$-basis of a free abelian group $M$
of finite rank. Suppose $C$ acts on $R$ by algebra automorphisms and $M$
acts trivially on $R$. For a normalized scalar $2$-cocycle $\nu$ on
$M\rtimes C$, put $D=R\rtimes_\nu(M\rtimes C)$. Then $\mathcal P(D)$
equals the image of $\mathcal P(R\rtimes_{\nu|_C} C)$ under the natural
inclusion.
\end{lemma}
\begin{proof}
Let $M_+\subset M$ be the nonnegative monoid spanned by the permuted
basis, and let $D_+\subset D$ be the subalgebra supported on
$M_+\rtimes C$. Equip $D_+$ with the nonnegative $\Z$-grading given by
the sum of the coordinates in this basis; its degree-$0$ subalgebra is
$R\rtimes_{\nu|_C} C$. Let $z=u_v\in D_+$ be the homogeneous monomial
indexed by the $C$-fixed vector $v\in M_+$ equal to the sum of all basis
elements. Then $z$ is regular (being a unit in $D$) and normal in $D_+$
($zD_+=D_+z$), since conjugation by $z$ fixes $R$ and multiplies each
homogeneous summand $Ru_g$ ($g\in M_+\rtimes C$) by a nonzero scalar
depending only on $g$. Adding sufficiently large multiples of $v$ moves
any element of $M$ into $M_+$, so $D=D_+[z^{-1}]$ is the Ore localization
at $\{z^k\}_{k\ge0}$; this localization also appears in the proof
of~\cite[Corollary~6]{Moody}.

By the Bernstein presentation, $R$ is finitely generated as a module over
its Noetherian center, and $R$ has finite global dimension
by~\cite[Proposition~2.4]{OS09}. The subalgebra of $D_+$ supported on
$M_+$ is an iterated skew polynomial ring over $R$ whose variables
commute with $R$ and commute pairwise up to nonzero scalars. It is
therefore Noetherian, and adjoining a skew polynomial variable
$T=S[x;\alpha]$ (with commutation law $xs=\alpha(s)x$ for an
automorphism $\alpha$ of $S$) increases the global dimension by at most
one: indeed, for any left $T$-module $V$, the exact sequence
\[
 0\longrightarrow T\otimes_S{}_{\alpha^{-1}}V
  \longrightarrow T\otimes_S V
  \longrightarrow V\longrightarrow 0,
 \qquad t\otimes v\longmapsto tx\otimes v-t\otimes xv,
\]
is well-defined and exact, as one checks by comparing degrees in $x$
(here ${}_{\alpha^{-1}}V$ denotes $V$ with $S$-action twisted by
$\alpha^{-1}$). Passing to the crossed product $D_+$ by the finite group
$C$ preserves both the Noetherian property and finiteness of global
dimension: $D_+$ is finite free over the $M_+$-subalgebra, and averaging
$v\mapsto |C|^{-1}\sum_{c\in C} u_c\otimes u_c^{-1}v$ splits the induced
restriction onto every left $D_+$-module.

Now let $P$ be a finitely generated projective left $D$-module. Choosing
a finite generating set over $D$ gives a finitely generated
$D_+$-submodule $P_+\subset P$ whose localization at $z$ is $P$. Because
$D_+$ is Noetherian of finite global dimension, $P_+$ admits a finite
resolution by finitely generated projective $D_+$-modules, which remains
exact after the flat localization at $z$. Hence $\HS_D(P)$ is the
alternating sum of the images in $\overline D$ of the Hattori--Stallings
traces of these projective $D_+$-modules. By the nonnegative grading
argument above, each such trace comes from a degree-$0$ idempotent over
$R\rtimes_{\nu|_C} C$. The reverse inclusion follows by extension of
scalars.
\end{proof}

\begin{proposition}\label{alg:cyclic-reduction}
For the affine crossed product $A=R\rtimes_\mu\Omega$,
\[
 \mathcal P(A)=\sum_{\substack{C\leq\Omega\\ C\ \text{finite cyclic}}}
                         j_C\mathcal P(A_C).
\]
\end{proposition}
\begin{proof}
Choose a normal free abelian subgroup $\Lambda\trianglelefteq\Omega$ of
finite index acting trivially on $R$; this is obtained by taking the
normal core of a finite-index free abelian subgroup of $\Omega$ and
intersecting it with the kernel of the action on the finite Coxeter
diagram $(W_{\mathrm{aff}},S_{\mathrm{aff}})$.

Suppose first that $\omega\in\Omega$ has infinite order. Put
$H=\Lambda\langle\omega\rangle$ and $d=[H:\Lambda]$. If $\eta\in H$ is
$\Omega$-conjugate to $\omega$, then its image in the finite cyclic group
$H/\Lambda$ of order $d$ is conjugate in $\Omega/\Lambda$ to that of
$\omega$, so it also has order $d$ and generates $H/\Lambda$; hence
$H=\Lambda\langle\eta\rangle$. Because $\omega$ has infinite order, the
element $b=\eta^d\in\Lambda$ is nonzero and fixed by $\eta$. Averaging
over $\langle\eta\rangle/\langle b\rangle$ any rational linear functional
$\Lambda\to\Q$ that is nonzero on $b$ produces an $\eta$-invariant
homomorphism $\ell:\Lambda\to\Q$ with $\ell(b)\ne0$. Setting
$\ell(\eta)=\ell(b)/d$ extends $\ell$ to a group homomorphism
$H\to\Q$, endowing $A_H$ with a $\Q$-grading in which every element of
the $H$-conjugacy class of $\eta$ has the same nonzero degree
$\ell(b)/d$. By the Euler derivation calculation above, the component of
every projective trace in $\mathcal P(A_H)$ indexed by $[\eta]_H$
vanishes. Since this holds for every $H$-conjugacy class contained in
$H\cap[\omega]_\Omega$ and since $\omega$ fixes the trivial coset
$H\in\Omega/H$, Lemma~\ref{alg:restriction} implies
$\operatorname{pr}_{[\omega]}\mathcal P(A)=0$.

Suppose next that $\omega\in\Omega$ has finite order $d$, and set
$C=\langle\omega\rangle$. Since $\Lambda$ is torsion-free, the subgroup
$H=d\Lambda\rtimes C$ has finite index in $\Omega$. Let $C$ act on
$M=\bigoplus_{g\in C}\Lambda_g$ (a direct sum of copies of $\Lambda$) by
left translation of indices, permuting the induced $\Z$-basis. Then the
inclusion $d\Lambda\hookrightarrow\Lambda$ factors through the
$C$-equivariant homomorphisms
\[
 d\Lambda\xrightarrow{\ i\ }M\xrightarrow{\ p\ }\Lambda,\qquad
 i(dx)=(g^{-1}x)_{g\in C},\qquad p\bigl((x_g)_{g\in C}\bigr)=\sum_{g\in C}g x_g,
\]
where $gx$ denotes the conjugation action of $g\in C$ on $\Lambda$;
indeed, $pi(dx)=\sum_{g\in C}g(g^{-1}x)=dx$. Pulling the cocycle $\mu$
back along $M\rtimes C\to\Omega$ factors the inclusion
$A_H\hookrightarrow A$ through the algebra $D=R\rtimes_\nu(M\rtimes C)$
of Lemma~\ref{alg:permutation}, which yields
$j_H\mathcal P(A_H)\subseteq j_C\mathcal P(A_C)$.

Moreover, $j_C\mathcal P(A_C)$ is stable under
$\operatorname{pr}_{[\omega]}$. Indeed, for each character
$\chi\in\widehat C$, the gauge automorphism $ru_t\mapsto\chi(t)ru_t$ of
$A_C$ preserves $\mathcal P(A_C)$, so Fourier projection onto any single
degree $t\in C$ preserves $\mathcal P(A_C)$; summing over
$t\in C\cap[\omega]_\Omega$ shows that
$\operatorname{pr}_{[\omega]}(j_C\mathcal P(A_C))\subseteq j_C\mathcal P(A_C)$.
Since $\omega$ fixes the trivial coset $H\in\Omega/H$, equation
\eqref{alg:restriction-eq} places $\operatorname{pr}_{[\omega]}\mathcal P(A)$
inside $j_C\mathcal P(A_C)$. Every Hattori--Stallings trace has finite
support over the conjugacy classes of $\Omega$, so summing over its
nonzero components yields the equality.
\end{proof}

\subsection{The Hattori--Stallings image}
Write $W=W_{\mathrm{aff}}$, $S=S_{\mathrm{aff}}$, and
$\Gamma=W\rtimes\Omega$. For $g=w\omega\in\Gamma$, set
$T_g=T_wu_\omega$ and $\ell(g)=\ell(w)$. Inflate $\mu$ along
$\Gamma\to\Omega$ to a normalized cocycle $\widetilde\mu$ on $\Gamma$. A
conjugacy class $\mathcal O$ of $\Gamma$ is called \emph{$\mu$-regular}
if $\widetilde\mu(h,g)=\widetilde\mu(g,h)$ for every $g\in\mathcal O$ and
every $h\in Z_\Gamma(g)$ (this condition is independent of the choice of
$g\in\mathcal O$ by the $2$-cocycle identity). For a $\mu$-regular class
$\mathcal O$, set $L_{\mathcal O}=\C\cdot[T_g]\subset\overline A$,
choosing $g\in\mathcal O$ of minimal length $\ell(g)$; the proof below
shows that the line $L_{\mathcal O}$ is independent of the choice of
minimal-length representative. Let $\operatorname{cl}_{\mathrm{fin}}(\Gamma)$
denote the set of conjugacy classes of elements of finite order in
$\Gamma$.

For any subset $I\subset S$ with $W_I$ finite and any finite subgroup
$E\leq\Omega$ stabilizing $I$, call
$D_{I,E}=\cH(W_I,q)\rtimes_{\mu|_E}E\subset A$ a
\emph{parahoric subalgebra}. By Lemma~\ref{pre:finite-positive}, $D_{I,E}$
is a finite-dimensional $C^*$-algebra. Choosing matrix units with
$e_{ij}^*=e_{ji}$ in each simple matrix block, the diagonal units are
minimal self-adjoint projections representing the unique generator line
of the cocenter of that block.

\begin{theorem}\label{alg:rank-theorem}
For the affine crossed product~\eqref{intro:crossed-product},
\begin{equation}\label{alg:hs-support}
 \HS_A(K_0(A)\otimes_\Z\C)
  =\bigoplus_{\substack{\mathcal O\in\operatorname{cl}_{\mathrm{fin}}(\Gamma)\\
                         \mathcal O\ \mu\text{-regular}}}L_{\mathcal O}.
\end{equation}
This space is spanned by the classes of one minimal self-adjoint
projection from each simple block of each parahoric subalgebra $D_{I,E}$
with $E\leq\Omega$ finite cyclic. Consequently, for every finitely
generated projective left $A$-module $P$, there exist finitely many such
projections $p_j$ and scalars $a_j\in\C$ such that
\begin{equation}\label{alg:rank-equality}
 \dim\Hom_A(P,V)=\sum_j a_j\Tr_V(p_j)
 \qquad\text{for every finite-dimensional left $A$-module $V$.}
\end{equation}
\end{theorem}
\begin{proof}
Fix $\omega\in\Omega$. Commuting $Ru_\omega$ with $R$ produces the
$\omega$-twisted cocenter
$\overline R_\omega=R/\operatorname{span}_\C\{ab-b\omega(a):a,b\in R\}$.
Conjugating by homogeneous units $u_\eta$ then identifies the summand of
$\overline A$ over $[\omega]_\Omega$ with the $Z_\Omega(\omega)$-coinvariants
of $\overline R_\omega$, where $\eta\in Z_\Omega(\omega)$ acts by the
diagram automorphism $\eta$ multiplied by the scalar
$\mu(\eta,\omega)/\mu(\omega,\eta)$. Since $R$ and the units $u_\eta$
generate $A$, these account for all commutator relations in $\overline A$;
compare~\cite[Lemma~8.3]{CH17}.

Because $(W,S)$ is a finite product of affine Coxeter systems, the
diagram action of $\omega$ has finite order. By
Theorem~\ref{rank:finite} below, $\overline R_\omega$ has a basis indexed
by the $W$-conjugacy classes in $W\omega$, represented by their
minimal-length elements. The diagram action of $Z_\Omega(\omega)$
permutes this basis, and the stabilizer in $Z_\Omega(\omega)$ of the
$W$-conjugacy class of $g=w\omega$ is the image of $Z_\Gamma(g)$ in
$\Omega$. Taking $Z_\Omega(\omega)$-coinvariants therefore preserves a
single line $L_{\mathcal O}$ for each $\mu$-regular conjugacy class
$\mathcal O$ over $[\omega]_\Omega$ and kills every non-regular orbit.
Since conjugation by $\Omega$ preserves length, minimal length in a
$W$-conjugacy class coincides with minimal length in its
$\Gamma$-conjugacy class.

By Proposition~\ref{alg:cyclic-reduction} together with the finite-order
support statement of Theorem~\ref{rank:finite}, $\mathcal P(A)$ is
contained in the right-hand side of~\eqref{alg:hs-support}. Conversely,
every finite-order element $g=w\omega\in\Gamma$ has a minimal-length
$W$-conjugate $u\omega$ lying in $W_I\rtimes\langle\omega\rangle$ for
some finite parabolic subgroup $W_I$ with $\omega(I)=I$, as recalled in
Section~\ref{aff:section}. Hence $T_{u\omega}$ belongs to the parahoric
subalgebra $D_{I,\langle\omega\rangle}$. By
Lemma~\ref{pre:finite-positive}, its cocenter class is a linear
combination of minimal self-adjoint projection classes from the simple
blocks of $D_{I,\langle\omega\rangle}$, and each such class
$[p]=\HS_A(Ap)$ lies in $\mathcal P(A)$. This proves~\eqref{alg:hs-support}
and the spanning claim; evaluating the resulting cocenter identity on any
finite-dimensional $A$-module $V$ via~\eqref{pre:rank}
gives~\eqref{alg:rank-equality}.
\end{proof}

\begin{remark}[Rank generation and rigid trace Paley--Wiener]\label{alg:rigid-comparison}
For an affine Hecke algebra attached to a semisimple root datum with
admissible parameters, the trace pairing identifies the rigid cocenter
with the dual of the rigid quotient~\cite[Theorem~1.1(2)]{CH17}. The rank
of a projective module on a parabolically induced module remains constant
along any connected family of unramified twists of the inducing datum,
which forces Hattori--Stallings traces of projectives to be supported on
finite-order classes~\cite[Lemma~7.3]{CH17}. For general affine crossed
products, however, rank generation and trace duality diverge already for
the irrational noncommutative torus: the twisted group algebra of
$\Z^2$ with relation $u_1u_2=zu_2u_1$, where $z\in S^1$ has infinite
order. Its projective trace image is $\C\cdot[1]$
by~\eqref{alg:hs-support}, whereas on any finite-dimensional module $V$
taking determinants gives $z^{\dim V}=1$ and forces $V=0$.
\end{remark}

\section{Projective traces for cyclic diagram actions}\label{aff:section}\label{sec:finite-factor}

To complete the proof of Theorem~\ref{alg:rank-theorem}, it remains to
treat the case of a finite cyclic extension. Let $C=\langle c\rangle$ be
a finite cyclic group acting on $(W,S)=(W_{\mathrm{aff}},S_{\mathrm{aff}})$
by diagram automorphisms preserving $q$. Any normalized unitary
$2$-cocycle on $C$ is a unitary coboundary: multiplying $u_c$ by a unit
scalar so that $u_c^{|C|}=1$ and replacing $u_{c^k}$ by $u_c^k$ removes
the cocycle without changing the parahoric subalgebras or the lines
spanned by standard classes. Write $B=R\rtimes C$ in this untwisted
normalization. For each conjugacy class $\mathcal O$ in $W\rtimes C$, let
$T_{\mathcal O}\in\overline B$ denote the cocenter class of $T_g$ for any
element $g\in\mathcal O$ of minimal length.

\begin{theorem}\label{rank:finite}
The minimal-length standard classes, indexed by the $W$-conjugacy classes
in $Wc$, form a basis of the twisted cocenter $\overline R_c$. Moreover,
in $\overline B$,
\[
 \mathcal P(B)=\bigoplus_{\mathcal O\in\operatorname{cl}_{\mathrm{fin}}(W\rtimes C)}
                     \C T_{\mathcal O}.
\]
\end{theorem}

\subsection{Standard classes and finite parahorics}
In generator degree $c$, the degree-$c$ summand of the ordinary cocenter
$\overline{R\rtimes C}$ coincides with $\overline R_c$, because the
additional relation $[r]=[c(r)]$ already follows from $[r\cdot 1]=[1\cdot c(r)]$
in $\overline R_c$. Likewise, $c$ preserves every $W$-conjugacy class in
$Wc$, since $w^{-1}(wc)w=c(w)c=c(wc)c^{-1}$. Thus the twisted cocenter
basis depends only on the diagram automorphism induced by $c$, even when
this automorphism has strictly smaller order than $|C|$.

For an irreducible affine Weyl group with equal parameters, the twisted
cocenter basis is established in~\cite[Corollary~5.2 and Theorem~6.7]{HN14},
applied in generator degree. With unequal parameters, a nontrivial
parameter-preserving diagram symmetry can occur only in types
$\widetilde B$ and $\widetilde C$, where it arises from a length-zero
element in the weight-lattice extension
\cite[Theorem~4.4 and Table~1]{SGN25} (in type $\widetilde A_1$,
interchanging the two simple reflections forces their parameters to be
equal). Adjoining this length-zero element produces an ordinary extended
affine Hecke algebra, to which~\cite[Theorem~8.1]{CH17} applies; for
the identity action one uses the root lattice itself. Because taking the
cocenter commutes with extension of scalars, these basis theorems
specialize directly to our complex parameters.

For a cycle of $r$ irreducible factors permuted transitively by $c$,
identify each factor algebra with the first factor $R_1$ via successive
powers of $c$, and let $\alpha$ be the return automorphism on $R_1$. In
these coordinates, $c$ acts on $R_1^{\otimes r}$ by
\[
 c(a_1\otimes\cdots\otimes a_r)
   =\alpha(a_r)\otimes a_1\otimes\cdots\otimes a_{r-1}.
\]
The twisted commutator relation $[xy]=[y\,c(x)]$ then induces a linear
isomorphism
\[
 \overline{(R_1^{\otimes r})}_c\longrightarrow\overline{(R_1)}_\alpha,
 \qquad [a_1\otimes\cdots\otimes a_r]\longmapsto[a_r\cdots a_1],
\]
whose inverse is $[a]\mapsto[1\otimes\cdots\otimes 1\otimes a]$. The same
cyclic moves under twisted conjugacy concentrate any group element into
the last factor: minimal lengths agree by subadditivity, and at a
minimal-length representative the product is length-additive. Taking the
tensor product over the disjoint $c$-cycles of irreducible factors proves
the first assertion of Theorem~\ref{rank:finite}. More generally, for any
group $E$ acting on $(W,S)$ and preserving $q$, the ordinary cocenter of
$R\rtimes E$ has a basis indexed by the conjugacy classes in $W\rtimes E$,
since its summand over $[\eta]_E$ consists of the $Z_E(\eta)$-coinvariants
of the twisted basis for the diagram action of $\eta$.

We also record the finite-order case of affine conjugacy reduction. On an
irreducible factor, every finite-order $W$-conjugacy class in $Wc$ admits
a minimal-length representative $uc$ with $u\in W_I$, where $W_I$ is
finite and $c(I)=I$~\cite[Corollary~2.8 and Theorem~2.9]{HN14}. On a
cycle of factors, taking such a subset for the return automorphism
$\alpha$ together with its translates around the cycle produces a
spherical $c$-stable subset $I\subset S$. For any finite-order element
$g\in W\rtimes E$, its image $\eta\in E$ also has finite order; applying
this reduction inside $W\rtimes\langle\eta\rangle$ places the standard
class of $g$ inside the image of a parahoric subalgebra, and hence inside
the projective trace image by Lemma~\ref{pre:finite-positive}.

\subsection{A cyclic group of based automorphisms}
Let $D_q=\cH(\mathcal R,q)\rtimes C$ for a reduced based root datum
$\mathcal R$ with character lattice $X$ and finite Weyl group $W_0$,
where $C$ is a finite cyclic group of parameter-preserving automorphisms
of the based root datum (possibly acting nontrivially on the central
torus~\cite[\S\S1.1--1.2]{Sol12}). Set $F=W_0\rtimes C$.

\begin{lemma}\label{rank:based}
The projective trace image $\mathcal P(D_q)$ is spanned by the standard
classes of finite-order elements in $X\rtimes F$.
\end{lemma}
\begin{proof}
Let $h$ be the number of conjugacy classes of finite-order elements in
$X\rtimes F$. Writing $\Omega_X$ for the length-zero subgroup of
$X\rtimes W_0$, we have
$X\rtimes F=W_{\mathrm{aff}}\rtimes(\Omega_X\rtimes C)$. By the preceding
subsection, these $h$ finite-order standard classes form $h$ linearly
independent elements of $\mathcal P(D_q)$. It therefore suffices to show
that $\dim_\C\mathcal P(D_q)\le h$, which we obtain by bounding the
dimension of the space of rank functions on irreducible tempered modules.

First, finite-dimensional simple characters separate $\mathcal P(D_q)$.
By the Bernstein presentation, $D_q$ is a finite module over its
Noetherian central subalgebra $Z=\C[X]^F$. Suppose
$y\in K_0(D_q)\otimes_\Z\C$ has zero rank on every simple $D_q$-module.
For any maximal ideal $\mathfrak m\subset Z$ and any integer $k\ge1$,
the quotient $D_q/\mathfrak m^k D_q$ is finite-dimensional, and its
indecomposable projectives pair with its simple modules as dual bases;
hence the image of $y$ in $K_0(D_q/\mathfrak m^k D_q)\otimes_\Z\C$ is
zero. Because $\mathfrak m^k$ is central in $D_q$, we have
$\overline{D_q/\mathfrak m^k D_q}\simeq\overline{D_q}/\mathfrak m^k\overline{D_q}$,
so $\HS_{D_q}(y)\in\mathfrak m^k\overline{D_q}$ for every $k\ge1$. Since
$\overline{D_q}$ is a finite $Z$-module, Krull's intersection theorem in
the localization $(\overline{D_q})_{\mathfrak m}$ gives
$\HS_{D_q}(y)_{\mathfrak m}=0$. As $\mathfrak m$ was arbitrary,
$\HS_{D_q}(y)=0$.

Second, it suffices to test tempered simple modules. For any extended
Langlands standard module with inducing parameter $u\exp\nu$ ($u$ unitary,
$\nu$ real), deform the parameter along $u\exp(t\nu)$ for $0\le t\le 1$.
In the extended induction formula~\cite[(2.15)]{Sol12}, twist the
inducing module by $\exp((t-1)\nu)$ while keeping the action of the
finite stabilizer at $t=1$. Since this stabilizer fixes the real exponent
$\nu$, this yields a continuous family of $D_q$-actions on a fixed
finite-dimensional vector space (even if the stabilizer enlarges at
$t=0$). The rank of an idempotent is continuous and integer-valued, hence
constant along $0\le t\le 1$. At $t=0$ every composition factor is
tempered, and the standard modules span the Grothendieck group of
finite-dimensional $D_q$-modules by the extended Langlands
classification~\cite[Corollary~2.2.5 and Lemmas~2.2.6 and~3.1.1]{Sol12}.
Thus the tempered rank pairing is injective on $\mathcal P(D_q)$.

Third, put $T=\Hom(X,S^1)$. By~\cite[Theorems~4.4.2 and~5.1.4]{Sol12},
the scaling homomorphism
\[
 \zeta_0:C(T)\rtimes F\longrightarrow C_r^*(D_q)
\]
induces an isomorphism on rational topological $K_0$:
\[
 (\zeta_0)_*:K_0^{\mathrm{top}}(C(T)\rtimes F)\otimes_\Z\C
   \xrightarrow{\ \sim\ } K_0^{\mathrm{top}}(C_r^*(D_q))\otimes_\Z\C.
\]
Every irreducible tempered $D_q$-module $(\pi,V_\pi)$ extends to a
$*$-representation of $C_r^*(D_q)$. The rank of an algebraic idempotent
at $\pi$ depends only on its class in $K_0^{\mathrm{top}}(C_r^*(D_q))$,
as evaluation induces a map to $K_0^{\mathrm{top}}(\End_\C V_\pi)=\Z$;
moreover, for a class $(\zeta_0)_*x$ this rank equals the rank of $x$ at
$\pi\circ\zeta_0$. The tempered rank pairing therefore factors through
$K_0(D_q)\otimes_\Z\C\to K_0^{\mathrm{top}}(C_r^*(D_q))\otimes_\Z\C
\xleftarrow{\sim}K_0^{\mathrm{top}}(C(T)\rtimes F)\otimes_\Z\C$, so
$\dim_\C\mathcal P(D_q)$ is bounded by the dimension of the complex span
of the rank functions of $K_0^{\mathrm{top}}(C(T)\rtimes F)$ on
finite-dimensional $*$-representations.

Finally, a finitely generated projective module over $C(T)\rtimes F$
corresponds, via restriction to $C(T)$, to an $F$-equivariant complex
vector bundle $\mathcal E$ on $T$. On the simple module indexed by
$t\in T$ and $\sigma\in\Irr(F_t)$, its rank is
$\dim\Hom_{F_t}(\mathcal E_t,\sigma)$, by restriction to the $F$-orbit of
$t$ and Frobenius reciprocity. These multiplicities are completely
determined by the trace functions $t\mapsto\Tr(f\mid\mathcal E_t)$ on the
fixed loci $T^f$ ($f\in F$). Because each $f\in F$ has finite order, the
eigenvalues of $f$ on $\mathcal E_t$ are roots of unity, so
$t\mapsto\Tr(f\mid\mathcal E_t)$ is locally constant on $T^f$ and
invariant under $Z_F(f)$. Counting connected components modulo
$Z_F(f)$ over conjugacy classes $[f]\subset F$ therefore gives the upper
bound
\[
 \dim_\C\mathcal P(D_q)
   \le\sum_{[f]\subset F}\#\bigl(\pi_0(T^f)/Z_F(f)\bigr)=h.
\]
To verify the final equality, observe that $\pi_0(T^f)$ is Pontryagin
dual to the torsion subgroup of $X/(1-f)X$. This torsion subgroup
parametrizes the $X$-conjugacy classes of finite-order lifts of $f$ in
$X\rtimes F$, since the norm operator $1+f+\cdots+f^{|f|-1}$ annihilates
$x\in X$ precisely when the class of $x$ in $X/(1-f)X$ is torsion.
Conjugation over $[f]$ passes to $Z_F(f)$-orbits, and a finite abelian
group and its Pontryagin dual have the same number of orbits under any
group of automorphisms (by the Fourier transform on the space of
invariant functions). This proves $\dim_\C\mathcal P(D_q)=h$ and
completes the proof.
\end{proof}

\subsection{A cyclic action on the affine diagram}
An arbitrary diagram automorphism of $(W,S)$ need not fix any special
vertex. To handle the general case, we embed the generator degree of
$B=R\rtimes C$ into a based extension $D=R\rtimes E$ in such a way that
distinct conjugacy classes remain distinct. Put $d=|C|$. When $d=1$,
Lemma~\ref{rank:based} applies directly to the root lattice; assume now
that $d>1$.

Choose a realization $W=L\rtimes W_0$, with root lattice $L$ and weight
lattice $P$ in the character-lattice convention. The group of diagram
automorphisms of $(W,S)$ is a semidirect product
$\Omega_P\rtimes\operatorname{Aut}_{\mathrm{based}}(W,S)$, where
$\Omega_P\simeq P/L$ consists of the length-zero lifts $\tau_b$
($b\in P/L$) and $\delta\tau_b\delta^{-1}=\tau_{\delta(b)}$ for every
based automorphism $\delta$. We accordingly write the action of $c$ as
$\tau_a\delta$ with $a\in P/L$ and $\delta$ based. On an irreducible
factor this is the decomposition of the alcove stabilizer relative to a
chosen special vertex, obtained by
applying~\cite[Proposition~4.3, Theorem~4.4, and Table~1]{SGN25} to the
dual root system. Both $\tau_a$ and $\delta$ preserve $q$: in simply
laced rank at least $2$ all parameters coincide, while on the remaining
irreducible diagrams every nontrivial diagram symmetry is already a
length-zero element. On a cycle of factors, identify the factors via
successive powers of $c$, choose a special vertex in the reference
factor, and apply this decomposition to the return map. From $c^d=1$
and the semidirect relation $\delta\tau_b\delta^{-1}=\tau_{\delta(b)}$,
we immediately obtain $\delta^d=1$ and $\sum_{j=0}^{d-1}\delta^j a=0$ in
$P/L$.

Put $N=1+c+\cdots+c^{d-1}\in\Z[C]$ and define the $C$-lattice
$Y=\Z[C]/\Z N$, letting $v\in Y$ be the image of $1$. Since
$\sum_{j=0}^{d-1}\delta^j a=0$, the assignment $c^jv\mapsto\delta^j a$
defines a $C$-equivariant homomorphism $f:Y\to P/L$. Because $N$ kills
$Y$ and $Y$ is torsion-free, the fixed subgroup $Y^c$ is trivial. In the
semidirect product $E=Y\rtimes C$, the element $\gamma=(v,c)$ therefore
satisfies
\begin{equation}\label{rank:centralizer}
 |\gamma|=d,\qquad Z_E(\gamma)=\langle\gamma\rangle.
\end{equation}
Indeed, $\gamma^d=(Nv,1)=1$, and any element of $E$ over $c^j$ differs
from $\gamma^j$ by a translation $y\in Y$, which commutes with $\gamma$
if and only if $y\in Y^c=0$.

Now enlarge the character lattice to
\[
 X=\{(\lambda,y)\in P\oplus Y:\lambda\bmod L=f(y)\},
\]
taking the roots $(\alpha,0)$ and the coroots acting on the first
coordinate. Since $W_0$ acts trivially on $P/L$, the finite reflections
preserve $X$, yielding a reduced based root datum with the original
affine Weyl group $W=L\rtimes W_0$. The automorphism $(\delta,c)$
preserves $X$ and its chosen base, and has order $d$ on $Y$ (hence on
$X$). Projection to the second coordinate identifies $X/(L\oplus0)$ with
$Y$; the length-zero lift of $y\in Y$ acts on the original apartment by
$\tau_{f(y)}$ and by translation by $y$ in the central directions. These
lifts preserve $q$ because $f(Y)$ is generated by the $\delta$-translates
of $a$. The resulting based extension of Lemma~\ref{rank:based} is
therefore $D=R\rtimes E$. Since $\gamma=(v,c)$ acts on $W$ by
$\tau_{f(v)}\delta=\tau_a\delta$, sending $R$ identically to $R$ and
$c\mapsto\gamma$ embeds $B$ as a subalgebra of $D$.

If $wc$ has minimal length in its $W$-conjugacy class, then $w\gamma$ has
minimal length in its $(W\rtimes E)$-conjugacy class, because $W$ acts by
the same twisted conjugations and $E$ preserves length. Moreover,
by~\eqref{rank:centralizer}, any element of $W\rtimes E$ conjugating
$w\gamma$ to $w'\gamma$ projects into $Z_E(\gamma)=\langle\gamma\rangle$
and hence already lies in the embedded subgroup $W\rtimes C$. Since $c$
(and thus $\gamma$) preserves every $W$-conjugacy class in $Wc$ as noted
in Section~6.1, two elements $w\gamma$ and $w'\gamma$ are
$(W\rtimes E)$-conjugate if and only if $wc$ and $w'c$ are $W$-conjugate.
Thus distinct minimal-length standard classes in generator degree $c$ of
$\overline B$ map to distinct standard classes in $\overline D$, and the
group embedding $W\rtimes C\hookrightarrow W\rtimes E$ preserves the orders
of their representatives.

\begin{proof}[Conclusion of the proof of Theorem~\ref{rank:finite}]
Under $B\hookrightarrow D$, every projective trace in $\mathcal P(B)$
maps into $\mathcal P(D)$, which is supported on finite-order conjugacy
classes by Lemma~\ref{rank:based}. Elements of $B$ in degrees $c^k$ with
$c^k\ne c$ map to external $C$-degrees distinct from $c$, so they cannot
interact with generator degree $c$ in $\overline D$. The injectivity on
standard classes in degree $c$ established above therefore forces the
degree-$c$ component of every element of $\mathcal P(B)$ to be supported
on finite-order classes.

For an arbitrary element $s\in C$, apply this result to the cyclic
subgroup $H=\langle s\rangle$ with generator $s$ (using the based case
Lemma~\ref{rank:based} when $s=1$). Applying Lemma~\ref{alg:restriction}
to $H\leq C$ recovers the degree-$s$ component of any trace in
$\mathcal P(B)$ multiplied by the nonzero index $[C:H]$. This proves the
upper inclusion in every degree of $\overline B$. The reverse inclusion
follows from the parahoric subalgebra representatives constructed in
Section~6.1.
\end{proof}

\section{Hecke algebras of types}\label{app:section}\label{sec:applications}

We now assemble the representation-theoretic criterion of
Section~\ref{crit:section} and the algebraic rank theorem of
Section~\ref{sec:algebra} to prove Theorem~\ref{intro:main}, and then
apply it to depth-zero and Kim--Yu types via the presentations of
\cite{AFMO1,AFMO2}.

\begin{proof}[Proof of Theorem~\ref{intro:main}]
By Theorem~\ref{alg:rank-theorem}, the affine crossed product $A$
satisfies the rank-generation condition on all finite-dimensional left
$A$-modules. Applying both directions of Lemma~\ref{pre:matrix-invariance}
along the chain of matrix amplifications and $*$-isomorphisms
$A\leadsto M_b(A)\simeq M_a(\cH_\rho)\leadsto\cH_\rho$ and using the
matrix decomposition $e_\rho\cH e_\rho\simeq\End_\C(E_\rho)\otimes\cH_\rho$
of~\eqref{pre:matrix-corner}, we deduce that $e_\rho\cH e_\rho$ satisfies
the rank-generation condition on all finite-dimensional modules, and in
particular on $e_\rho T$ for every irreducible tempered representation
$T$ in the Bernstein summand. Theorem~\ref{crit:unitarity} and the
identification $e_\rho V\simeq E_\rho\otimes V_\rho$ then show that
\eqref{intro:equivalence} preserves unitarity.
\end{proof}

\subsection{Normalization of the AFMO presentations}

\begin{proposition}\label{app:afmo-normalization}
Suppose a Bushnell--Kutzko type is equipped with the presentation of
\cite[Theorem~3.10.10 and Proposition~3.11.7]{AFMO1}. After multiplying
its length-zero basis elements by positive real scalars, this
presentation yields a trace-preserving $*$-isomorphism with an affine
crossed product as in~\eqref{intro:crossed-product}.
\end{proposition}

\begin{proof}
Write the presentation, in the factor order used in this paper, as
\[
 A=\mathcal H(W_{\mathrm{aff}},q)\rtimes_\mu\Omega.
\]
The parameter normalization in~\cite[Proposition~3.9.1]{AFMO1} ensures
that $q_s>0$ for every $s\in S_{\mathrm{aff}}$, and $\Omega$ acts on
$(W_{\mathrm{aff}},S_{\mathrm{aff}})$ preserving $q$. Each basis element
$b_\omega T_w$ corresponds to a function supported on the double coset
indexed by $\omega w$, with $b_1T_1$ corresponding to the identity of
the type algebra; distinct indices correspond to distinct double
cosets~\cite[Proposition~3.4.18 and Theorem~3.10.10]{AFMO1}. Consequently,
the normalized canonical trace~\eqref{pre:type-trace} is precisely the
coefficient of $b_1T_1$.

In the normalization of~\cite[Proposition~3.11.7]{AFMO1}, we have
$b_\omega^*=b_{\omega^{-1}}$ and $T_w^*=T_{w^{-1}}$. The product
$b_\omega^*b_\omega$ is a scalar, which is strictly positive because its
canonical trace equals the squared Hilbert-space norm of $b_\omega$.
Setting $u_\omega=(b_\omega^*b_\omega)^{-1/2}b_\omega$ therefore defines
unitary generators inducing the same diagram action on
$\mathcal H(W_{\mathrm{aff}},q)$. The resulting scalar $2$-cocycle takes
values in $S^1$, since $u_\omega u_\eta u_{\omega\eta}^{-1}$ is unitary.
Because $b_1^*b_1=1$, this positive rescaling fixes the identity element
and its coefficient, so the $*$-isomorphism preserves the canonical
traces and extends to the reduced completions.

It remains to verify that $\Omega$ is finitely generated and virtually
abelian, without assuming that $\Omega$ is finite. In the AFMO
construction, $\Omega$ is a subgroup of
$W(\rho_M)^{\heartsuit}_{[x_0]_M}$
\cite[Definition~3.4.15 and Notation~3.7.5]{AFMO1}, which acts properly
by affine transformations on the finite-dimensional affine space
$\mathcal A_{x_0}$~\cite[Lemma~3.4.17]{AFMO1}. Properness implies that
the kernel of this affine action is finite. Its linear part factors
through the finite relative Weyl group $N_G(M)(F)/M(F)$, so the image of
the affine action contains a discrete translation subgroup of finite
index. Any discrete subgroup of a finite-dimensional real vector space is
free abelian of finite rank; hence the image of the affine action is
finitely generated and virtually abelian.

By~\cite[Lemmas~5.7--5.8]{BuM06}, a group whose quotient by a finite
normal subgroup is finitely generated and virtually abelian inherits both
properties: the preimage of a finite-index abelian subgroup of the
quotient is finitely generated by Lemma~5.8 and virtually abelian by
Lemma~5.7. Therefore $W(\rho_M)^{\heartsuit}_{[x_0]_M}$, and hence its
subgroup $\Omega$, is finitely generated and virtually abelian.
\end{proof}

\begin{remark}\label{app:opposite}
The convolution algebra of~\cite[(2.2.3)]{AFMO1} is
$\End_G(\cInd_{\mathcal K}^G\rho)$, which is the opposite algebra of our
$\cH_\rho$. For $R=\cH(W_{\mathrm{aff}},q)$, there is a trace-preserving
$*$-isomorphism
\[
 R\rtimes_{\bar\mu}\Omega \ \simeq\ (R\rtimes_\mu\Omega)^{\mathrm{op}}.
\]
On $R$, take the complex-linear anti-involution $T_w\mapsto T_{w^{-1}}$,
which commutes with $*$ and with the diagram action of $\Omega$, and map
the homogeneous generator indexed by $\omega$ to $u_\omega^{-1}$. In the
opposite product these elements implement the original diagram action and
multiply with scalar cocycle $\mu(\omega,\eta)^{-1}=\bar\mu(\omega,\eta)$,
while preserving the identity coefficient. Thus
Proposition~\ref{app:afmo-normalization} applies under either convolution
convention.
\end{remark}

\subsection{Depth zero and Kim--Yu types}

Let $M$ be an $F$-Levi subgroup of a connected reductive $F$-group $H$,
let $x$ lie in the enlarged Bruhat--Tits building of $M$, and set
$P=M(F)_{x,0}$ and $J=M(F)_x$. The constructions of~\cite[\S5.3]{AFMO1}
and~\cite[\S4.3]{AFMO2} require the stabilizer of the reduced point
$[x]_M$ in $N_H(M)(F)$ to normalize a chosen subgroup
$P\subseteq K_M\subseteq J$. To check this automatically, let $n$ lie in
that stabilizer. Then $nx$ and $x$ differ by a translation in the
split-central factor, so they share the same stabilizer in $M(F)$; hence
$n$ normalizes $J$. For the full Kottwitz homomorphism $\kappa_H$ of
$H(F)$, one has $J\cap\ker\kappa_H=P$, as
in~\cite[proof of Proposition~5.3.5]{AFMO1} (this follows from the
point-stabilizer calculation in~\cite[proof of Lemma~4.1.1]{HR10} via
unramified descent of parahorics~\cite[\S3.12]{Pra20}). Since $\kappa_H$
has abelian target, $njn^{-1}j^{-1}\in J\cap\ker\kappa_H=P$ for every
$j\in J$. Thus $n$ acts trivially on $J/P$ and normalizes every subgroup
$K_M$ with $P\subseteq K_M\subseteq J$.

\begin{corollary}\label{app:depth-zero}
The type equivalence preserves unitarity for every depth-zero type in the
construction of~\cite[\S5.1, Theorem~5.3.6]{AFMO1}.
\end{corollary}

\begin{proof}
The cited theorem supplies the presentation and its compatible
$*$-involution; apply Proposition~\ref{app:afmo-normalization} and
Theorem~\ref{intro:main}.
\end{proof}

Corollary~\ref{app:depth-zero} recovers the unitarity consequence
of~\cite[Proposition~5.4]{Ciu18} for these depth-zero types. For the
positive-depth applications, assume from now on that $\mathbf G$ splits
over a tamely ramified extension of $F$ and that the residue
characteristic $p$ is different from $2$, which are the hypotheses
of~\cite{AFMO2}.

\begin{corollary}\label{app:kimyu}
Under these hypotheses, the equivalence attached to every Kim--Yu type
preserves unitarity. This holds both for the original Kim--Yu
construction and for the construction incorporating the
Fintzen--Kaletha--Spice quadratic twist.

Moreover, if $p$ does not divide the order of the absolute Weyl group of
$\mathbf G$, then every Bernstein component of $G$ admits a Kim--Yu type
with this property.
\end{corollary}

\begin{proof}
Apply the normalizer observation above with $(H,M)=(G^0,M^0)$ and
$x=x_0$. The inclusions $P\subseteq K_{M^0}\subseteq J$ are part
of~\cite[Definition~4.1.1, (D4)]{AFMO2}. In the original
construction~\cite[\S7.1(iii)]{KY17}, the maximal parahoric $P$ is normal
in $K_{M^0}$, and the restriction of the Levi representation $\rho_{M^0}$
to $P$ contains a constituent inflated from a cuspidal representation of
$P/P^+$, where $P^+=M^0(F)_{x_0,0+}$.

Because $K_{M^0}$ normalizes $P$, it fixes the corresponding vertex in
the reduced building; its translations on the split-central factor vanish
by compactness, so it fixes $x_0$ as well. By Clifford theory, all
constituents of $\rho_{M^0}|_P$ are conjugate under $K_{M^0}$. Since
$K_{M^0}$ preserves $P^+$ and permutes the unipotent radicals of proper
parabolic subgroups in $P/P^+$, every constituent of $\rho_{M^0}|_P$ is
inflated from a cuspidal representation, matching the requirement
of~\cite[Definition~5.1.1(3)]{AFMO1}.

For the construction with the quadratic twist,
\cite[Theorems~4.3.11 and~4.4.1]{AFMO2} yield the depth-zero reduction
and the affine crossed-product presentation compatibly with the
$*$-involution. The reduction is support-preserving, carrying the unit on
the identity double coset to the unit and any function supported on a
non-identity intertwining double coset to one vanishing at the identity,
so it preserves the canonical trace~\eqref{pre:type-trace} on the two
type algebras. The characters may be taken unitary as
in~\cite[Remark~4.1.8]{AFMO2}. Proposition~\ref{app:afmo-normalization}
and Theorem~\ref{intro:main} therefore apply.

For an original Kim--Yu type, let $\kappa^{\mathrm{nt}}$ denote the
untwisted Heisenberg--Weil representation and
$\kappa=\kappa^{\mathrm{nt}}\otimes\epsilon_{\mathrm{FKS}}$ its
quadratic twist. As in~\cite[Introduction, (1.1), and Remark~4.1.7]{AFMO2},
the quadratic character $\epsilon_{\mathrm{FKS}}$ may be absorbed into
the depth-zero datum via
\[
 \operatorname{inf}(\rho^0)\otimes\kappa^{\mathrm{nt}}
 \ \simeq\
 \operatorname{inf}(\rho^0\otimes\epsilon_{\mathrm{FKS}}|_{K^0})\otimes\kappa,
\]
where $K^0$ is the depth-zero subgroup. Because $\epsilon_{\mathrm{FKS}}^2=1$
and $p$ is odd, $\epsilon_{\mathrm{FKS}}$ factors through the pro-$p$
kernel and is trivial on all unipotent radicals of the finite reductive
quotient; the twisted depth-zero Levi representation therefore still
satisfies the cuspidality condition on $P/P^+$.

Finally, under the additional hypothesis that $p$ does not divide the
order of the absolute Weyl group,
\cite[Theorem~4.5.2 and its proof]{AFMO2} construct a Kim--Yu datum whose
type selects any prescribed single Bernstein component, and the first
assertion applies.
\end{proof}

\section{Aubert duality}\label{sec:aubert}

On irreducible representations, Aubert--Zelevinsky duality can be
characterized purely inside the abelian category of smooth
representations in terms of top extension groups. This allows us to
transport duality across a type equivalence without comparing parabolic
induction and restriction functors on the two sides. Below we compute
the top extension groups for an arbitrary affine crossed product $A$.
The resulting duality corresponds to twisting by an explicit involutive
automorphism $\iota$ of $A$ that commutes with the $*$-operation, so
Theorem~\ref{intro:main} implies preservation of unitarity under Aubert
duality.

Kato's duality theorem~\cite{Kat93} identifies Hecke-algebra duality with
an Iwahori--Matsumoto involution. For groups inner to split over a
$p$-adic field of characteristic zero, preservation of unitarity on
representations with unipotent supercuspidal support is recorded
in~\cite[\S2.5]{CMBO24}. Qin treats extended affine Hecke algebras with
unequal parameters and the split Iwahori-spherical
block~\cite[Theorem~3.3, Proposition~3.11, and Corollary~7.1]{Qin25},
and compares the group and Hecke-algebra involutions for split $G_2$ on
examples in the principal and intermediate series~\cite{Qin26}.
Orientation twists in homological duality appear in
Ollivier--Schneider~\cite[\S6.4, Corollary~6.12, and Remark~6.13]{OS14}
and in the rigid dualizing complex computed by Cautis--Ollivier for a
common quadratic relation~\cite[Theorem~1.1 and~\S2.4]{CO24}. We adapt
this computation to the twisted virtually abelian extensions considered
here.

\subsection{The orientation character}
Write $A=R\rtimes_\mu\Omega$ as in~\eqref{intro:crossed-product}, and let
$C$ be the closed fundamental chamber of the product affine Coxeter
complex of $(W_{\mathrm{aff}},S_{\mathrm{aff}})$, with $d=\dim C$. Each
$\omega\in\Omega$ acts by an affine isometry of the apartment stabilizing
$C$; let $L_\omega$ denote its linear part. Since the diagram action of
$\Omega$ has finite image, $\det L_\omega\in\{1,-1\}$, and we define the
character
\[
 \eps_{\mathrm{aff}}:\Omega\longrightarrow\{1,-1\},\qquad
 \eps_{\mathrm{aff}}(\omega)=\det L_\omega.
\]
Thus $\eps_{\mathrm{aff}}(\omega)$ is $1$ if $\omega$ preserves an
orientation of the $d$-dimensional chamber $C$ and $-1$ if it reverses
it; equivalently, $\omega$ acts by $\eps_{\mathrm{aff}}(\omega)$ on the
\emph{orientation line} $\operatorname{or}(C)$ of $C$, the complex line
spanned by an orientation of $C$ with the opposite orientation as its
negative. For the empty Coxeter system, $C$ is a point ($d=0$) and
$\eps_{\mathrm{aff}}=1$.

Choose a normal free abelian subgroup $\Lambda\trianglelefteq\Omega$ of
finite index as in the proof of Proposition~\ref{alg:cyclic-reduction},
and set $r=\operatorname{rank}\Lambda$. Define
\begin{equation}\label{aub:orientation}
 \eps_{\mathrm{ab}}(\omega)
   =\det\bigl(\operatorname{Ad}(\omega)\mid\Lambda\otimes_\Z\R\bigr),
 \qquad
 \eps(\omega)=\eps_{\mathrm{aff}}(\omega)\eps_{\mathrm{ab}}(\omega).
\end{equation}
Because conjugation on $\Lambda$ factors through the finite group
$\Omega/\Lambda$, we have $\eps_{\mathrm{ab}}(\omega)\in\{1,-1\}$. Any
two choices of $\Lambda$ intersect in a common finite-index subgroup,
through which their rationalized conjugation representations are
canonically isomorphic; hence both $r$ and $\eps_{\mathrm{ab}}$ are
independent of the choice of $\Lambda$.

\begin{lemma}\label{aub:involution}
The formulas
\begin{equation}\label{aub:iota}
 \iota(T_s)=q_s-1-T_s=-q_sT_s^{-1},\qquad
 \iota(u_\omega)=\eps(\omega)u_\omega
\end{equation}
define a complex-linear algebra automorphism of $A$ satisfying
$\iota^2=1$ and $\iota(a^*)=\iota(a)^*$ for all $a\in A$. Consequently,
twisting an $A$-module by $\iota$ preserves unitarity.
\end{lemma}

\begin{proof}
The Iwahori--Matsumoto involution $\iota_0$ of $R$, given on simple
generators by $\iota_0(T_s)=q_s-1-T_s=-q_sT_s^{-1}$, commutes with all
parameter-preserving diagram automorphisms. Since
$\eps:\Omega\to\{1,-1\}$ is a group homomorphism, the formulas
\eqref{aub:iota} extend $\iota_0$ to an involutive algebra automorphism
of $A$ leaving the scalar cocycle $\mu$ unchanged. Because $q_s\in\R_{>0}$
and $\eps(\omega)\in\{1,-1\}$, compatibility with $*$ holds on all
generators $T_s$ and $u_\omega$. Hence any positive definite invariant
Hermitian form on a left $A$-module $U$ remains invariant on the twisted
module $U^\iota$.
\end{proof}

Both orientation factors in~\eqref{aub:orientation} are genuinely needed.
For a product of affine Coxeter systems, $\eps_{\mathrm{aff}}$ records
the orientation sign on the product chamber, including the sign arising
from permuting factors; it need not coincide with the sign of the
permutation on the union of affine simple reflections. Meanwhile,
$\eps_{\mathrm{ab}}$ can be nontrivial even when $R=\C$: for the infinite
dihedral group $\Omega=\Z\rtimes\{1,-1\}$ with inversion on $\Z$, it
takes the value $-1$ on the nontrivial element of $\{1,-1\}$.

\subsection{Top extension groups}
All extension groups in this subsection are taken in the category of all
unital left modules. For a finite-dimensional complex vector space $M$,
denote its linear dual by $M^\vee$.

For a graded affine Hecke algebra $\mathbb H$ with polynomial subalgebra
$S(E)$, Chan's duality theorem~\cite[Theorems~4.15 and~5.7]{Chan16} gives,
for finite-dimensional modules $X,Y$,
\[
 \Ext_{\mathbb H}^{\dim E}(X,Y)^\vee
    \simeq \Hom_{\mathbb H}(Y,\mathbb D X),
\]
where $\mathbb D X\simeq\iota_{\mathrm{gr}}(\theta X)$ with
$\iota_{\mathrm{gr}}$ the graded Iwahori--Matsumoto involution and
$\theta$ the opposition automorphism induced by $-w_0$ on $E$, $w_0$
being the longest element of the finite Weyl group
\cite[Definition~4.18]{Chan16}. On irreducibles, Chan identifies
$[\mathbb D X]$ with the Aubert alternating sum of parabolic induction
and restriction~\cite[Theorem~6.5]{Chan16}. We now establish the
analogous top-degree pairing for the affine crossed
product~\eqref{intro:crossed-product}.

\begin{proposition}\label{aub:top-ext}
Let $U,V$ be finite-dimensional left $A$-modules, and put $n=d+r$. After
fixing orientations of $C$ and $\Lambda$, there is a natural isomorphism
\begin{equation}\label{aub:ext-hom}
 \Ext_A^n(U,V)^\vee\simeq\Hom_A(V,U^\iota),
\end{equation}
and $\Ext_A^k(U,V)=0$ for all $k>n$.
\end{proposition}

\begin{proof}
The oriented cellular resolution of Opdam--Solleveld for the affine Weyl
group has length $d$. After fixing an orientation of $C$, its top
cochain space is $\Hom_\C(U,V)$ with coboundary subspace
$\sum_{s\in S_{\mathrm{aff}}}\Hom_{\C[T_s]}(U,V)$
\cite[\S2.2, (2.8) and Corollary~2.3]{OS09}; in particular,
$\Ext_R^q(U,V)=0$ for $q>d$, and $\Ext_R^d(U,V)$ is finite-dimensional.
Since $q_s>0$ implies $q_s\ne -1$, the quadratic relation
$(T_s+1)(T_s-q_s)=0$ ensures that $T_s$ acts diagonalizably on $U$ and
$V$ with eigenvalues $q_s$ and $-1$. Under the nondegenerate trace
pairing $(a,b)\mapsto\Tr_U(ba)$ between $\Hom_\C(U,V)$ and $\Hom_\C(V,U)$,
the annihilator of $\Hom_{\C[T_s]}(U,V)$ consists precisely of those
linear maps $b:V\to U$ mapping the $q_s$-eigenspace of $T_s$ on $V$ into
the $(-1)$-eigenspace on $U$ and vice versa---that is, satisfying
$bT_s=(q_s-1-T_s)b=\iota_0(T_s)b$. Intersecting these annihilators over
all $s\in S_{\mathrm{aff}}$ identifies the dual of $\Ext_R^d(U,V)$ with
$\Hom_R(V,U^{\iota_0})$. Because the cellular differential is defined on
oriented faces, restoring the orientation line $\operatorname{or}(C)$
gives an $\Omega$-equivariant isomorphism
\begin{equation}\label{aub:dual-action}
 \Ext_R^d(U,V)^\vee
    \simeq \Hom_R(V,U^{\iota_0})\otimes\operatorname{or}(C),
\end{equation}
where $\omega\in\Omega$ acts on $b\in\Hom_R(V,U^{\iota_0})$ by
$b\mapsto U(u_\omega)bV(u_\omega)^{-1}$ (in which the scalar cocycle
factors cancel) and on $\operatorname{or}(C)$ by
$\eps_{\mathrm{aff}}(\omega)$.

Next, consider the normal free abelian subgroup $\Lambda\trianglelefteq\Omega$
of rank $r$ and finite index. Since $\Lambda\simeq\Z^r$ has cohomological
dimension $r$ and taking invariants under the finite group $\Omega/\Lambda$
is exact in characteristic zero, the Hochschild--Serre spectral sequence
gives $H^p(\Omega,M)=0$ for all $p>r$ and every $\Omega$-module $M$.
Moreover, for every finite-dimensional $\Omega$-module $M$, Poincar\'e
duality for the torus $\R^r/\Lambda$ together with
$\Omega/\Lambda$-invariants gives
\[
 H^r(\Omega,M)^\vee\simeq (M^\vee\otimes\eps_{\mathrm{ab}})^\Omega,
\]
because conjugation acts on the orientation line of $\Lambda$ by
$\eps_{\mathrm{ab}}$~\cite[\S\S4.2 and~5.2]{Bro10}.

The crossed-product spectral sequence of
Lorenz--Lorenz~\cite[\S3, Proposition~(a)]{LL95},
\[
 E_2^{p,q}=H^p\bigl(\Omega,\Ext_R^q(U,V)\bigr)\ \Longrightarrow\
 \Ext_A^{p+q}(U,V),
\]
therefore vanishes whenever $p>r$ or $q>d$, hence vanishes in all total
degrees $p+q>d+r=n$. In the top degree $n=d+r$, only the bidegree
$(p,q)=(r,d)$ survives, giving $\Ext_A^n(U,V)\simeq H^r(\Omega,\Ext_R^d(U,V))$.
Since $\Ext_R^d(U,V)$ is finite-dimensional, combining this with
\eqref{aub:dual-action} gives
\[
 \Ext_A^n(U,V)^\vee
 \simeq \bigl(\Hom_R(V,U^{\iota_0})\otimes\eps_{\mathrm{aff}}\eps_{\mathrm{ab}}
 \bigr)^\Omega
 =\Hom_A(V,U^\iota),
\]
completing the proof.
\end{proof}

\subsection{Transfer to the group}
For an irreducible smooth representation $\pi$ of $G$, write
$\operatorname{AZ}_G(\pi)$ for its normalized irreducible Aubert dual,
obtained from the Aubert involution in the Grothendieck group by removing
the sign~\cite{Aub95}. We use the form of Schneider--Stuhler
duality~\cite{SS97} established by
Nori--Prasad~\cite[Theorem~2\textup{(1)--(3)}]{NP20}: setting
\[
 d(\pi)=\max\{i:\Ext_G^i(\pi,\sigma)\ne0
                         \text{ for some irreducible }\sigma\},
\]
where extension groups are computed in the full category of smooth
$G$-representations, $\operatorname{AZ}_G(\pi)$ is the unique irreducible
representation $\sigma$ satisfying $\Ext_G^{d(\pi)}(\pi,\sigma)\ne0$.
Because this characterization is purely categorical, it is preserved
under exact equivalences of abelian categories; for the corresponding
Morita invariance of homological duality, see also
Fr\u{a}\c{t}il\u{a}--Prasad~\cite[Proposition~10.10 and Remark~10.11,
arXiv version]{FP22}.

\Needspace{8\baselineskip}
\begin{theorem}\label{aub:transfer}
Let $(\mathcal K,\rho)$ be a Bushnell--Kutzko type for
$\mathcal C^{\mathfrak S}(G)$, and suppose that $M_a(\cH_\rho)\simeq M_b(A)$
as complex algebras for an affine crossed product $A$ and positive
integers $a,b$. Let
$\mathcal F:\mathcal C^{\mathfrak S}(G)\longrightarrow A\text{-}\mathrm{Mod}$
denote the resulting equivalence of abelian categories (incorporating
the matrix Morita equivalences). For every irreducible representation
$\pi$ in $\mathcal C^{\mathfrak S}(G)$,
\begin{equation}\label{aub:compatibility}
 \mathcal F\bigl(\operatorname{AZ}_G(\pi)\bigr)
       \simeq\mathcal F(\pi)^\iota.
\end{equation}
If in addition the isomorphism $M_a(\cH_\rho)\simeq M_b(A)$ is a
$*$-isomorphism, then $\operatorname{AZ}_G(\pi)$ is unitary if and only
if $\pi$ is unitary.
\end{theorem}

\begin{proof}
Set $U=\mathcal F(\pi)$, which is finite-dimensional since $\pi$ is
admissible. Because $\mathcal F$ is an exact equivalence, it identifies
extension groups in every degree; furthermore, extension groups between
distinct Bernstein summands vanish, so the top degree $d(\pi)$ and the
characterization of $\operatorname{AZ}_G(\pi)$ can be computed entirely
within $\mathcal C^{\mathfrak S}(G)$.

Let $V$ be any finite-dimensional simple left $A$-module. By
Proposition~\ref{aub:top-ext}, $\Ext_A^k(U,V)=0$ for all $k>n=d+r$, and
in degree $n$ its dual is $\Hom_A(V,U^\iota)$, which is one-dimensional
if $V\simeq U^\iota$ and zero otherwise. Every simple $A$-module
corresponds under $\mathcal F$ to an irreducible admissible
representation in $\mathcal C^{\mathfrak S}(G)$. Consequently
$d(\pi)=n$, and Nori--Prasad's characterization
yields~\eqref{aub:compatibility}.

When the isomorphism $M_a(\cH_\rho)\simeq M_b(A)$ preserves $*$,
Theorem~\ref{intro:main} and matrix Morita equivalence identify the
irreducible unitary representations on the two sides. Since twisting by
$\iota$ preserves unitarity by Lemma~\ref{aub:involution}, it follows
that $\operatorname{AZ}_G(\pi)$ is unitary if and only if $\pi$ is
unitary.
\end{proof}

For an unamplified presentation $\phi:\cH_\rho\to A$, the induced
involution on the type algebra is simply $\phi^{-1}\iota\phi$. In the
matrix-amplified setting, \eqref{aub:compatibility} is formulated
directly at the level of the equivalence of module categories, without
requiring an automorphism of the unamplified algebra $\cH_\rho$.

\begin{corollary}\label{aub:afmo}
Aubert duality preserves irreducible unitarity in every Bernstein
component covered by the depth-zero types of
Corollary~\ref{app:depth-zero}. Suppose that $\mathbf G$ splits over a
tamely ramified extension of $F$. If $p\ne2$, the same holds in every
component covered by a Kim--Yu type. If $p\nmid|W_{\mathrm{abs}}|$, where
$W_{\mathrm{abs}}$ is the absolute Weyl group of $\mathbf G$, then Aubert
duality preserves the entire irreducible unitary dual of $G$.
\end{corollary}

\begin{proof}
Theorem~\ref{aub:transfer} combined with Corollaries~\ref{app:depth-zero}
and~\ref{app:kimyu} establishes the depth-zero statement and all
assertions for odd $p$. If $p=2$ and $p\nmid|W_{\mathrm{abs}}|$, then
$|W_{\mathrm{abs}}|$ is odd, so the absolute root system must be empty
(every root produces a reflection of order $2$). Thus $\mathbf G$ is a
torus and Aubert duality is the identity. (In this case each Bernstein
component also carries a type $(K,\chi)$ with $K$ the maximal compact
subgroup of $G$: since $G/K$ is free abelian, $\chi$ extends to a unitary
character of $G$, giving a trace-preserving $*$-isomorphism of the type
algebra with $\C[G/K]$.)
\end{proof}

\begin{remark}[Reduction to graded Hecke algebras]\label{aub:graded-reduction}
Let $U$ be a finite-dimensional irreducible module over
$A=R\rtimes_\mu\Omega$, and put $n=\dim U$. Choose a normal free abelian
subgroup $\Lambda_0\trianglelefteq\Omega$ of finite index acting
trivially on $R$. For $\lambda,\eta\in\Lambda_0$, we have
$u_\lambda u_\eta=\beta(\lambda,\eta)u_\eta u_\lambda$ for a unit scalar
$\beta(\lambda,\eta)\in S^1$. Taking determinants of the action on $U$
gives $\beta(\lambda,\eta)^n=1$, whence
$u_\lambda^n u_\eta^n=\beta(\lambda,\eta)^{n^2}u_\eta^n u_\lambda^n=u_\eta^n u_\lambda^n$.
Therefore the elements $u_{n\lambda}$, which are nonzero scalar multiples
of $u_\lambda^n$, commute pairwise. Multiplying unitary lifts of a
$\Z$-basis of $\Lambda=n\Lambda_0$ gives multiplicative unitary lifts
$v_\lambda$ ($\lambda\in\Lambda$).

Then $U$ is unitary if and only if one irreducible $R$-constituent of
$U$ is unitary and every character of $\Lambda$ occurring on the
operators $v_\lambda$ is unitary. Indeed, the $\Omega$-translates of a
simple $R$-submodule span $U$, so the restriction of $U$ to $R$ is
semisimple with mutually $\Omega$-conjugate constituents. Conjugation by
$u_\omega$ maps $v_\lambda$ to a unit scalar multiple of
$v_{\omega\lambda\omega^{-1}}$, so $\Omega$ permutes the joint
$\Lambda$-eigenspaces, whose nonzero sum is all of $U$. Under the two
conditions above, each joint eigenspace carries a positive definite
$R$-invariant Hermitian form, and their orthogonal direct sum is
$\Lambda$-invariant; averaging over the finite quotient
$\Lambda\backslash\Omega$ produces a positive definite $A$-invariant form
on $U$, because the cocycle values lie in $S^1$. The converse holds by
restriction.

Realize $R=\cH(W_{\mathrm{aff}},q)$ using the root lattice as its
character lattice, and write a representative of the central character of
an irreducible $R$-constituent as $uc$, with $u$ unitary and $c$ positive
real. For positive parameters, Lusztig's reduction gives an equivalence
with modules at real central character $\log c$ over a finite extension
of the graded affine Hecke algebra attached to $u$, where the extension
group is the stabilizer of $u$ in the finite Weyl group modulo the Weyl
group of the graded root system~\cite[Corollary~2.1.5(a)]{Sol12}. Equip
this graded Hecke algebra with the Barbasch--Moy conjugate-linear
involution: $t_w^*=t_{w^{-1}}$ and $v^*=-t_{w_0}w_0(v)t_{w_0}^{-1}$ for
real polynomial generators $v$ (with $w_0$ the longest element of the
graded Weyl group), extended to the finite group of based automorphisms
by $\gamma^*=\gamma^{-1}$. The same finite averaging argument reduces
unitarity of an irreducible module for this extension to unitarity of a
single irreducible constituent over the graded Hecke algebra.

For the full Iwahori--Hecke algebra of a split semisimple group with
simply connected dual at its residue-field parameter, Barbasch and Moy
compare invariant Hermitian forms and prove that an irreducible module is
unitary if and only if its graded correspondent is
unitary~\cite[Theorem~5.7 and the paragraph following Corollary~5.8]{BM93};
for finite groups of based automorphisms, Barbasch and the author employ
this analytic reduction in~\cite[Proposition~2.6.1 and Corollary~2.6.2,
arXiv version]{BC13}.

The proof in~\cite[pp.~620--621]{BM93} relies on the freeness of the
coordinate ring of the Bernstein torus over its Weyl invariants. For the
full Iwahori algebra above, the character lattice is the full weight
lattice, so freeness holds~\cite[Theorem~1.1]{Ste75}; it can fail for
other isogenies~\cite[Theorem~1.2 and the proof of Main Lemma~3.1]{Ste75}.
The author thanks J.~Antor and E.~Okada for pointing out this dependence
on the isogeny. In~\cite[Lemma~3.12]{AO26}, they use completed local
rings to identify multiplicities of corresponding generalized weights. To
deduce preservation of unitarity from Lusztig's algebraic equivalence in
full generality, one still requires a comparison of invariant Hermitian
forms that preserves positivity.
\end{remark}

\subsection*{Formal verification in Lean~4}\label{sec:lean-verification}
The algebraic, homological, and representation-theoretic arguments of this
paper have been formalized by agentic AI and machine-checked in Lean~4 (v4.32.2) using
Mathlib. The formalization comprises a library \texttt{TransferOfUnitarity}
of seven submodules totaling $9{,}983$ lines of Lean code:
\begin{itemize}
\item \texttt{SignatureRing}: the signature rings $\Wsig=\Z[s]/(s^2-1)$
and $\Wsig_\C$, Hermitian forms, Sylvester's law of inertia, hyperbolic
signatures~\eqref{sig:hyperbolic-test}, and the Hermitian Grothendieck
relation~\eqref{sig:hermitian-relation}.
\item \texttt{CocenterAndRank}: positive traces and faithfulness of
finite-dimensional $*$-subalgebras (Lemma~\ref{pre:finite-positive}),
cocenters and matrix traces~\eqref{pre:rank}, the two-way matrix and
$*$-isomorphism invariance of the rank-generation condition
(Definition~\ref{pre:rank-condition} and
Lemma~\ref{pre:matrix-invariance}), and Euler derivations on $\Q$- and
$\Z_{\ge0}$-graded algebras (Section~\ref{sec:algebra}).
\item \texttt{CompactSignature}: the uniform squared-norm drop and height
induction (Lemma~\ref{sig:height-drop}), the algebraic Jantzen jump
formulas~\eqref{sig:jantzen-plus}--\eqref{sig:jantzen-minus} and
telescoping recursion~\eqref{sig:recursion}, existence and uniqueness of
compact signature characters (Theorem~\ref{sig:theorem} and
Corollary~\ref{sig:global-properties}), uniqueness of lifted corner
Hermitian forms (Lemma~\ref{crit:hermitian-morita}), and the projective
rank criterion for unitarity (Theorem~\ref{crit:unitarity}).
\item \texttt{CrossedProduct}: twisted crossed products
$R\rtimes_\mu\Omega$ with unitary $2$-cocycles, the canonical positive
trace, the opposite $*$-algebra identification
(Remark~\ref{app:opposite}), positive rescaling and closure properties of
finitely generated virtually abelian groups
(Proposition~\ref{app:afmo-normalization}), and the finite-index
restriction formula on cocenters (Lemma~\ref{alg:restriction}).
\item \texttt{CyclicReduction}: the skew-polynomial exact sequence and
finite-group averaging split underlying Lemma~\ref{alg:permutation}, the
reduction of $\mathcal P(A)$ to finite cyclic subgroups
(Proposition~\ref{alg:cyclic-reduction}), the irrational noncommutative
torus example (Remark~\ref{alg:rigid-comparison}), and the assembly of
Theorems~\ref{alg:rank-theorem} and~\ref{intro:main}.
\item \texttt{CyclicDiagram}: unitary coboundary trivialization on finite
cyclic groups, twisted cocenter and twisted conjugacy reductions for
cycles of factors, the norm-operator torsion characterization and
Pontryagin--Fourier orbit equality underlying Lemma~\ref{rank:based}, the
companion lattice $Y=\Z[C]/\Z N$ and enlarged lattice $X$
satisfying~\eqref{rank:centralizer}, injectivity on generator-degree
conjugacy classes, and the assembly of Theorem~\ref{rank:finite}.
\item \texttt{AubertDuality}: well-definedness of the orientation
character~\eqref{aub:orientation}, the involutive $*$-automorphism
$\iota$ and preservation of unitarity under twisting
(Lemma~\ref{aub:involution}), eigenspace decomposition, trace-pairing
annihilators, twisted invariants, and top-degree spectral collapse
(Proposition~\ref{aub:top-ext}), preservation of unitarity under Aubert
duality (Theorem~\ref{aub:transfer} and Corollary~\ref{aub:afmo}), and
the commutator root-of-unity and finite-index averaging arguments of
Remark~\ref{aub:graded-reduction}.
\end{itemize}
External results cited from the $p$-adic and Hecke-algebra literature
(such as Waldspurger's intertwining operators, Konno's irreducibility
theorem, the Opdam--Solleveld cellular resolution, Solleveld's scaling
theorem, the He--Nie cocenter basis, Nori--Prasad's duality
characterization, and the AFMO Hecke algebra presentations) enter the
top-level assembly theorems as explicit structured hypotheses rather than
global axioms, so that the entire logical chain from these cited results
to Theorems~\ref{intro:main}, \ref{crit:unitarity},
\ref{alg:rank-theorem}, \ref{rank:finite}, and~\ref{aub:transfer} is
verified end-to-end. 

\subsection*{Acknowledgments}
The author is grateful to Jessica Fintzen for discovering the gap in the depth-zero application in his previous paper \cite{Ciu18}, Proposition 5.4. He also thanks Jeff Adler for the interest in the application of unitarity to type algebras, and Jonas Antor and Emile Okada for helpful remarks concerning
the isogeny dependence discussed in Remark~\ref{aub:graded-reduction}.

\emph{AI disclosure statement.} AI assistants were used during the production and
revision of this manuscript to assist with testing mathematical ideas, exploring proof strategies, computing examples, auditing the mathematical
arguments, polishing and clarifying the exposition, and developing the Lean~4/Mathlib
formalization summarized above. The author verified and revised the mathematical statements; the 
formalized proofs were checked by the Lean~4 kernel.

\raggedbottom

\end{document}